\documentclass[11pt,a4paper]{amsart}
\usepackage[T1]{fontenc}
\usepackage{lmodern}
\usepackage{amsmath,amssymb,amsthm,mathtools}
\usepackage[margin=28mm]{geometry}
\usepackage{microtype}
\usepackage{booktabs,array,enumitem}
\usepackage{xcolor}
\usepackage[colorlinks=true,linkcolor=blue!40!black,citecolor=blue!40!black,urlcolor=blue!40!black]{hyperref}
\hypersetup{pdftitle={IA Automorphisms of Free Metabelian Poisson Algebras},pdfauthor={Constantinos E. Kofinas and Ualbai Umirbaev}}
\newtheorem{theorem}{Theorem}[section]
\newtheorem{proposition}[theorem]{Proposition}
\newtheorem{lemma}[theorem]{Lemma}
\newtheorem{corollary}[theorem]{Corollary}
\theoremstyle{remark}
\newtheorem{remark}[theorem]{Remark}
\DeclareMathOperator{\Aut}{Aut}
\DeclareMathOperator{\IAut}{IAut}
\DeclareMathOperator{\TAut}{TAut}
\DeclareMathOperator{\ATAut}{ATAut}
\DeclareMathOperator{\GL}{GL}
\DeclareMathOperator{\SL}{SL}
\DeclareMathOperator{\Sym}{Sym}
\DeclareMathOperator{\tr}{tr}
\newcommand{\id}{\mathrm{id}}
\newcommand{\T}{\mathsf T}
\numberwithin{equation}{section}
\setlist[enumerate]{itemsep=3pt,topsep=5pt}

\title[IA Automorphisms of Metabelian Poisson Algebras]{IA Automorphisms of Free Metabelian Poisson Algebras}
\author[Constantinos E. Kofinas]{Constantinos E. Kofinas}
\address{Department of Mathematics, University of the Aegean, Karlovassi 83200, Samos, Greece}
\email{kkofinas@aegean.gr}
\author[Ualbai Umirbaev]{Ualbai Umirbaev}
\address{Department of Mathematics, Wayne State University, Detroit, MI 48202, USA}
\address{Center for Theoretical and Applied Algebra, Al-Farabi Kazakh National University,\newline Almaty, 050040, Kazakhstan}
\email{umirbaev@wayne.edu}
\date{}

\begin{document}
\begin{abstract}
Let $K$ be a field and let $Q_n$ be the free unital metabelian Poisson
algebra of rank $n$, realized by $\Sym(M_n)/\langle M_n'M_n'\rangle$,
where $M_n$ is the free metabelian Lie algebra of rank $n$.
For $n\geq4$, we prove in arbitrary characteristic that every IA automorphism of $Q_n$ is a finite product
of IA Chein automorphisms conjugated by elements of the group generated
by the linear automorphisms and a single mixed quadratic elementary
automorphism.
In characteristic zero, the augmentation-preserving almost tame group
is generated by the linear group and six explicit automorphisms with
homogeneous increments of degrees $2,2,3,3,4,4$, or by the linear group
and one explicit inhomogeneous automorphism. These specified generating
sets fail in every positive characteristic. In characteristic different
from two, none of the six maps belongs to the subgroup generated by
the linear automorphisms and the other listed maps of no greater degree.
This property fails in characteristic two.
Over every field, we construct two equivariant trace homomorphisms
to polynomial differential two-forms that vanish on tame IA automorphisms
and are compatible with stabilization. Their pair is surjective for
$n\geq4$ over every field and for $n=3$ in characteristic different
from two. For $n\geq3$, an IA automorphism is stably tame if and only
if both traces vanish. In characteristic zero and rank at least five,
vanishing of both traces is equivalent to tameness. We also obtain
tame coordinate completions and homogeneous stably wild automorphisms
of arbitrarily high degree.
\end{abstract}
\keywords{Metabelian Poisson algebra; IA automorphism; Chein automorphism;
tame automorphism; Fox derivative; trace homomorphism.}
\maketitle

\section{Introduction and principal results}

Makar-Limanov, Turusbekova, and Umirbaev proved that every automorphism
of a free Poisson algebra in two variables over a field of characteristic
zero is tame \cite{MLTU}. Makar-Limanov and Umirbaev subsequently proved
that, in characteristic zero, the automorphism group of a free Poisson
field in two variables is isomorphic to the plane Cremona group
\cite{MLU16}.

Umirbaev studied tame and almost tame automorphisms of free metabelian
Lie algebras in \cite{UmirbaevI,UmirbaevII} and proved that every
automorphism of a free metabelian Lie algebra of rank at least four over
an arbitrary field is almost tame. In \cite{KofinasUmirbaevAssociative},
Kofinas and Umirbaev obtained generation results and constructed two trace homomorphisms
for IA automorphisms of free metabelian associative algebras.
For free metabelian Poisson algebras, the multiplication operators and
right-adjoint operators on the commutator ideal require a different
coefficient algebra for the construction of the trace homomorphisms.

Throughout the paper, $K$ is an arbitrary field unless otherwise stated.
Lie brackets are alternating, including in characteristic two.
For $n\geq2$, let $L_n$ be the free Lie algebra on $x_1,\ldots,x_n$, set
$M_n=L_n/L_n''$, and define
\[
 Q_n=\Sym(M_n)/\langle ab:a,b\in M_n'\rangle.
\]
The bracket on the symmetric algebra is the one extending the Lie
bracket by the Leibniz rule. The displayed ideal is a Poisson ideal.
Equivalently, $Q_n$ is the free unital Poisson algebra satisfying
\[
 [a,b][c,d]=0,\qquad [[a,b],[c,d]]=0.
\]
Indeed, $Q_n$ satisfies these identities,
and any choice of images for the free generators in an algebra satisfying
them factors uniquely through the free metabelian Lie algebra, its
symmetric Poisson algebra, and the displayed ideal.

We distinguish this unital variety from the nonunital convention in
which the ideal generated by both products and brackets is abelian for
both operations.
The latter condition would imply $(ab)(cd)=0$, whereas the polynomial
subalgebra of $Q_n$ contains the nonzero element $x_1^4$.

Let $J$ be the associative ideal generated by all brackets, and identify
$Q_n/J$ with $P=K[t_1,\ldots,t_n]$, where $t_i$ is the image of $x_i$.
A bar denotes reduction modulo $J$. An IA endomorphism induces the
identity on $P$. The IA group is
$\IAut(Q_n)=\ker\bigl(\Aut(Q_n)\longrightarrow\Aut(P)\bigr)$.
All automorphisms in this paper are unital $K$-linear Poisson
automorphisms. For $f_1,\ldots,f_n\in Q_n$, the tuple
$(f_1,\ldots,f_n)$ denotes the endomorphism $x_i\mapsto f_i$,
$1\leq i\leq n$. Products mean composition of algebra maps:
$(\phi\psi)(f)=\phi(\psi(f))$, and
$[\phi,\psi]=\phi\psi\phi^{-1}\psi^{-1}$.

A \emph{Chein automorphism} fixes all free generators except possibly one.
An \emph{elementary automorphism} has changed component
$ax_i+f$, where $a\in K^\times$ and $f$ belongs to the Poisson subalgebra
generated by the other variables. The subgroups generated by these two
types are denoted by $\ATAut(Q_n)$ and $\TAut(Q_n)$, respectively.
An automorphism is tame or almost tame if it belongs to the corresponding
subgroup. An automorphism is wild if it is not tame. It is stably tame
if it becomes tame after adjoining finitely many free generators
and extending by the identity, and stably wild otherwise. Denote by $\TAut(P)$ the tame subgroup of
$\Aut(P)$, generated by elementary polynomial automorphisms. A subscript
$0$ means preservation of the augmentation sending all free generators
to zero. By Lemma~\ref{prelim:split}, we identify polynomial automorphisms
with their lifts to $Q_n$.
We identify $\GL_n(K)$ with the group of linear automorphisms of $Q_n$.
Unless otherwise specified, indices of free generators range from $1$
to $n$.

For $n\geq4$, let $q$ denote the elementary polynomial automorphism
$x_1\mapsto x_1+x_2x_3$ fixing the other generators, and let
$\mathcal Q=\langle\GL_n(K),q\rangle$.

\begin{theorem}[IA generation]\label{main:IA}
Let $K$ be an arbitrary field and $n\geq4$. Every $\phi\in\IAut(Q_n)$
is a finite product
\[
 \phi=\prod_{\nu=1}^N g_\nu\chi_\nu g_\nu^{-1},
\]
where each $\chi_\nu$ is an IA Chein automorphism and each
$g_\nu\in\mathcal Q$. In particular, every IA automorphism is almost tame.
\end{theorem}

For the remaining generation results, assume $n\geq4$ and set $c=[x_2,x_3]$.
We use the grading in which each free generator has degree one and
both multiplication and bracketing preserve total degree. The increment of a Chein automorphism
mapping $x_i$ to $x_i+h$ is $h$. Such an automorphism is homogeneous
of degree $d$ if its nonzero increment is homogeneous of degree $d$.
Each map in the following table fixes $x_2,\ldots,x_n$.
\begin{center}
\begin{tabular}{clc}
\toprule
Map&Changed component&Increment degree\\
\midrule
$\epsilon$&$x_1+x_2^2$&$2$\\
$\sigma$&$x_1+c$&$2$\\
$\rho$&$x_1+x_1c$&$3$\\
$\tau$&$x_1+[c,x_1]$&$3$\\
$\alpha$&$x_1+x_1^2c$&$4$\\
$\chi$&$x_1+x_1[c,x_1]$&$4$\\
\bottomrule
\end{tabular}
\end{center}

Set $c'=[x_2,x_4]$ and define
\[
 \Theta=
 \bigl(x_1+x_2^2+(1+x_1+x_1^2)c+(1+x_1)[c',x_1],
 x_2,\ldots,x_n\bigr).
\]

\begin{theorem}[Finite generators]\label{main:finite}
For $\operatorname{char}K=0$ and $n\geq4$,
\[
\begin{aligned}
 \TAut_0(Q_n)&=\langle\GL_n(K),\epsilon,\sigma\rangle,\\
 \ATAut_0(Q_n)&=\langle\GL_n(K),\epsilon,\sigma,\rho,\tau,\alpha,\chi\rangle.
\end{aligned}
\]
Moreover, $\Theta$ is an automorphism and
$\ATAut_0(Q_n)=\langle\GL_n(K),\Theta\rangle$.
Therefore, the minimum number of additional generators modulo the
linear group is one when inhomogeneous increments are allowed.
Translations can be adjoined to generate the full unital almost tame
group.
\end{theorem}

Write $\mathcal S=\{\epsilon,\sigma,\rho,\tau,\alpha,\chi\}$.
For $n\geq4$ and $\operatorname{char}K\ne2$, the six maps in $\mathcal S$
are degree-wise independent modulo linear automorphisms
(Theorem~\ref{trace:independence}).

Write $\Omega^q=\Omega^q_{P/K}$ for the $P$-module of polynomial
differential $q$-forms and denote by $d:\Omega^q\to\Omega^{q+1}$
the exterior derivative. For $n\geq3$, define
\[
\begin{aligned}
 A_m&=(x_1+x_1^m[x_2,x_3],x_2,\ldots,x_n) &&(m\geq1),\\
 B_r&=(x_1+x_1^r[[x_2,x_3],x_1],x_2,\ldots,x_n) &&(r\geq0).
\end{aligned}
\]

\begin{theorem}[Poisson trace and stable wildness]\label{main:trace}
Let $K$ be an arbitrary field and $n\geq2$. There is a homomorphism
\[
 \Psi=(\mu,\omega):
 \IAut(Q_n)\longrightarrow
 \Omega^2_{P/K}\oplus\Omega^2_{P/K}
\]
which vanishes on tame IA automorphisms and is compatible with adjoining
free generators. For every $\phi\in\IAut(Q_n)$ and $\beta\in\Aut(Q_n)$
with polynomial image $g$,
\[
 \Psi(\beta\phi\beta^{-1})=(g^*\mu(\phi),g^*\omega(\phi)),
\]
where $g^*$ denotes polynomial pullback on differential forms.
For $n\geq3$, $\omega$ is surjective. The pair $\Psi$ is surjective
if $n\geq4$, or if $n=3$ and $\operatorname{char}K\ne2$.
For $n\geq3$, every $B_r$ is stably wild. The map $A_m$ is stably wild
if and only if $m\cdot1_K\ne0$; if $m\cdot1_K=0$, it is tame for
$n\geq4$ and becomes tame after adjoining one generator for $n=3$.
\end{theorem}

\begin{theorem}[Tameness and stable tameness]\label{main:tameness}
Let $n\geq3$ and $\phi\in\IAut(Q_n)$. Over an arbitrary field $K$,
$\phi$ is stably tame if and only if $\Psi(\phi)=0$. If $\phi$ is
stably tame, its extension fixing one additional generator is tame
for $n\geq4$; for $n=3$, two additional generators suffice.
If $\operatorname{char}K=0$ and $n\geq5$, then $\phi$ is tame if
and only if $\Psi(\phi)=0$.
\end{theorem}

In particular, for $\operatorname{char}K=0$ and $n\geq5$, any system
of $n-3$ prescribed coordinates of an automorphism with tame polynomial
image extends to a tame automorphism
(Corollary~\ref{tame:coordinates}).

The trace construction is related to the noncommutative Fox trace for
metabelian Lie algebras in \cite{MiasnikovShestakov} and the two-component
associative construction in \cite[Section~4]{KofinasUmirbaevAssociative}.

\section{Preliminaries}

Since $M_n$ is the direct sum of the linear span of $x_1,\ldots,x_n$
and $M_n'$, the algebra $Q_n$ has the vector-space
decomposition
\[
 Q_n=K[x_1,\ldots,x_n]\oplus J,\qquad
 J=K[x_1,\ldots,x_n]\otimes_K M_n'.
\]
By construction, $J^2=0$. Since $[M_n',M_n']=0$, by the Leibniz rule we also have $[J,J]=0$: every term of $[pa,qb]$, for $p,q\in
K[x_1,\ldots,x_n]$ and $a,b\in M_n'$, contains either $[a,b]$
or two factors from $J$.
We identify $P=K[t_1,\ldots,t_n]$ with the associative subalgebra
$K[x_1,\ldots,x_n]$ of $Q_n$, where $t_i$ corresponds to $x_i$.

On $J$ define the operators $t_im=x_im$ and $u_im=[m,x_i]$.
The multiplication operators commute. By the Leibniz rule and Jacobi,
for $m\in J$,
\[
\begin{aligned}
 u_j(t_im)-t_i(u_jm)&=m[x_i,x_j]=0,\\
 u_j(u_im)-u_i(u_jm)&=[m,[x_i,x_j]]=0.
\end{aligned}
\]
Therefore, $J$ is a module over $R=P[u_1,\ldots,u_n]$.
Write $c_{jk}=[x_j,x_k]$. By alternation and Jacobi,
\[
 c_{jj}=0,\qquad c_{jk}=-c_{kj},\qquad
 u_\ell c_{jk}=u_kc_{j\ell}+u_jc_{\ell k}.
\]
Let $e_1,\ldots,e_n$ be the standard columns of $I_n$, and write
$u=(u_1,\ldots,u_n)$ and $v_{jk}=u_ke_j-u_je_k$.
For a multi-index $\beta=(\beta_1,\ldots,\beta_n)\in\mathbb Z_{\geq0}^n$,
write $|\beta|=\sum_{i=1}^n\beta_i$ and
$u^\beta=u_1^{\beta_1}\cdots u_n^{\beta_n}$.
We use analogous notation for ordered monomials in other variables.

\begin{lemma}\label{prelim:module}
The $R$-linear map $\partial:J\to R^n$, defined by
$\partial(c_{jk})=v_{jk}$, is an isomorphism onto
$\ker(u:R^n\to R)$.
\end{lemma}
\begin{proof}
Over $U=K[u_1,\ldots,u_n]$, the ideal $M_n'$ is generated by the
$c_{jk}$ subject to the relations of alternation, skew-symmetry and
Jacobi displayed above. Indeed, the direct sum of the linear span of
$x_1,\ldots,x_n$ and the module defined by these generators and
relations, with $[x_i,x_j]=c_{ij}$, the prescribed right-adjoint
actions and zero bracket between module elements, is a Lie algebra
with the universal property of a free metabelian Lie algebra.
By exactness of the Koszul complex of the regular sequence
$u_1,\ldots,u_n$, the map $c_{jk}\mapsto v_{jk}$ identifies $M_n'$
with $\ker(u:U^n\to U)$. Extending scalars from $U$ to $R$, we
obtain the assertion.
\end{proof}

For an IA endomorphism $\phi$ with $\phi(x_i)=x_i+h_i$, $h_i\in J$,
define its Jacobian matrix by
$J(\phi)=I_n+(\partial h_1\ \cdots\ \partial h_n)$,
and denote the $i$th entry of $\partial(m)$ by $\partial_i(m)$.

\begin{lemma}\label{prelim:linearity}
An IA endomorphism $\phi$ with $\phi(x_i)=x_i+h_i$ restricts to an
$R$-linear map on $J$. For every $m\in J$,
\[
 \phi(m)=m+\sum_i\partial_i(m)h_i,\qquad
 \partial(\phi(m))=J(\phi)\partial(m).
\]
\end{lemma}
\begin{proof}
Since $\phi(J)\subseteq J$ and $J^2=[J,J]=0$, for $m\in J$,
\[
\begin{aligned}
 \phi(x_im)&=(x_i+h_i)\phi(m)=x_i\phi(m),\\
 \phi([m,x_i])&=[\phi(m),x_i+h_i]=[\phi(m),x_i].
\end{aligned}
\]
Therefore, the restriction of $\phi$ to $J$ is $R$-linear.
Also,
\[
 \phi(c_{jk})=[x_j+h_j,x_k+h_k]
 =c_{jk}+u_kh_j-u_jh_k
 =c_{jk}+\sum_i\partial_i(c_{jk})h_i.
\]
By $R$-linearity, the first identity holds for every $m\in J$.
Applying $\partial$, we obtain the second identity.
\end{proof}

\begin{proposition}\label{prelim:matrix}
The map $\phi\mapsto J(\phi)$ is a group isomorphism
\[
 \IAut(Q_n)\simeq G:=\{A\in\SL_n(R):uA=u\}.
\]
Moreover, $J(\phi\psi)=J(\phi)J(\psi)$ for all IA endomorphisms
$\phi,\psi$ of $Q_n$.
\end{proposition}
\begin{proof}
Let $\phi(x_i)=x_i+h_i$ and $\psi(x_i)=x_i+k_i$. Since
$(\phi\psi)(x_i)=x_i+h_i+\phi(k_i)$, by
Lemma~\ref{prelim:linearity},
$\partial(h_i+\phi(k_i))=\partial(h_i)+J(\phi)\partial(k_i)$.
Therefore, $J(\phi\psi)=J(\phi)J(\psi)$. By injectivity of
$\partial$, the map $\phi\mapsto J(\phi)$ is injective.
If $\phi$ is an automorphism, by the chain rule $J(\phi)$ is
invertible. By Lemma~\ref{prelim:module}, $uJ(\phi)=u$ and
$J(\phi)\equiv I_n\pmod{(u_1,\ldots,u_n)R}$. Since the units of
$R$ are the nonzero elements of $K$, we obtain $\det J(\phi)=1$.

Conversely, let $A\in G$. By Lemma~\ref{prelim:module}, the columns
of $A-I_n$ determine unique elements $h_1,\ldots,h_n\in J$ and
hence an IA endomorphism $\phi$ satisfying $J(\phi)=A$. Applying
the same construction to $A^{-1}$, we obtain an IA endomorphism
$\psi$. By the chain rule and injectivity, $\phi\psi=\psi\phi=\id$.
\end{proof}

For $1\leq i\leq n$ and $h\in Q_n$, let $C_i(h)$ be the
endomorphism mapping $x_i$ to $x_i+h$ and fixing the other generators.
When $x=x_i$, we also write $C_x(h)=C_i(h)$.
Write $J_i=\sum_{j<k,\ j,k\ne i}Rc_{jk}$.

\begin{lemma}\label{prelim:chein}
Let $1\leq i\leq n$ and $h\in J$. Then $C_i(h)$ is an automorphism
if and only if $h\in J_i$. For $h,k\in J_i$,
$C_i(h)C_i(k)=C_i(h+k)$ and $C_i(h)^{-1}=C_i(-h)$.
The Jacobian matrices of the IA Chein automorphisms fixing all
generators other than $x_i$ are precisely the matrices
$I_n+ze_i^\T$, where $uz=0$ and $z_i=0$.
\end{lemma}
\begin{proof}
If $C_i(h)$ is an automorphism, by Proposition~\ref{prelim:matrix},
$1=\det(I_n+\partial(h)e_i^\T)=1+\partial_i(h)$.
Therefore, $\partial_i(h)=0$. By the Koszul relations among the
variables $u_j$, $j\ne i$, over $K[t_1,\ldots,t_n,u_i]$, the column
$\partial(h)$ belongs to the submodule generated by the $v_{jk}$
with $j,k\ne i$. By injectivity of $\partial$, we obtain $h\in J_i$.

Conversely, if $h\in J_i$, the endomorphism $C_i(h)$ fixes every
$c_{jk}$ with $j,k\ne i$. By Lemma~\ref{prelim:linearity}, it fixes
$J_i$ pointwise. By direct substitution, we obtain the composition and
inverse formulas. The matrix characterization follows from
Proposition~\ref{prelim:matrix} and the preceding determinant
calculation.
\end{proof}

For pairwise distinct indices $i,j,k$, set
$T_{i;jk}(f)=C_i(f(t,u)c_{jk})$, where $f\in R$.
By Lemma~\ref{prelim:chein}, every IA Chein automorphism is a product
of these maps. The polynomial image of an arbitrary Chein automorphism
$\phi$ fixes all but one variable. Its changed component is $at_i+b$,
where $a\in K^\times$ and $b$ is independent of $t_i$. Denote this
polynomial automorphism by $g$ and identify it with its polynomial
lift. Then $g^{-1}\phi$ is an IA Chein automorphism and
$\phi=g(g^{-1}\phi)$.

\begin{lemma}\label{prelim:split}
Polynomial substitution defines a splitting
$\Aut(Q_n)=\IAut(Q_n)\rtimes\Aut(P)$.
For $g=(g_1,\ldots,g_n)\in\Aut(P)$, the induced automorphism $g_R$
of $R$ is defined by
\[
 g_R(t_i)=g_i(t),\qquad
 g_R(u_i)=\sum_j\frac{\partial g_i}{\partial t_j}u_j.
\]
Write $f^g=g_R(f)$ for $f\in R$ and
$Q_g=(\partial g_j/\partial t_i)_{i,j}$. For every
$\phi\in\IAut(Q_n)$,
\[
 J(g\phi g^{-1})=Q_gJ(\phi)^gQ_g^{-1},
\]
where the superscript denotes entrywise coefficient substitution.
\end{lemma}
\begin{proof}
A polynomial automorphism and its polynomial inverse remain inverse
under substitution in $Q_n$, so the polynomial lifts define a splitting.
The action on multiplication operators is immediate. By the
Leibniz rule, for $m\in J$,
$[m,g_i(x)]=\sum_j\frac{\partial g_i}{\partial x_j}[m,x_j]$.
Thus $g$ acts semilinearly on $J$ with coefficient automorphism $g_R$.
Writing $g_{a,i}=\partial g_i/\partial t_a$, by the Leibniz rule,
$g(c_{ij})=\sum_{a,b}g_{a,i}g_{b,j}c_{ab}$. Therefore,
\[
 \partial(g(c_{ij}))=\sum_{a,b}g_{a,i}g_{b,j}v_{ab}
 =Q_gv_{ij}^g.
\]
By semilinearity, $\partial(g(m))=Q_g\partial(m)^g$ for every $m\in J$.

Let $\phi(x_i)=x_i+h_i$. Since $J^2=0$, for every polynomial $p$,
$\phi(p(x))=p(x)+\sum_i h_i\frac{\partial p}{\partial x_i}$.
Applying this equality to the components of $g^{-1}$ and then
applying $g$, by the ordinary inverse Jacobian identity, we obtain
the row of increments of $g\phi g^{-1}$:
$(g(h_1),\ldots,g(h_n))Q_g^{-1}$. Applying $\partial$ to its entries,
we have
$J(g\phi g^{-1})-I_n=Q_g(J(\phi)-I_n)^gQ_g^{-1}$.
\end{proof}

\section{Generation of IA automorphisms}
\label{special:section}\label{ia:sec-generation}

In this section $K$ is an arbitrary field and $n\geq4$. Let
$\mathcal N$ be the subgroup of $\IAut(Q_n)$ generated by the
conjugates $g\chi g^{-1}$, where $\chi$ is an IA Chein automorphism
and $g\in\mathcal Q$, and let $H=J(\mathcal N)$.
The group $\mathcal N$ contains every IA Chein automorphism and is
normalized by $\mathcal Q$. By Lemma~\ref{prelim:chein},
\begin{equation}\label{special:one-column}
 I_n+ze_i^\T\in H\qquad\text{if }uz=0\text{ and }z_i=0.
\end{equation}
We follow the normalizer method of
\cite[Proposition~3.1]{KofinasUmirbaevAssociative}.

A matrix $A\in G$ is special with respect to $k$, $1\leq k\leq n$,
if $Ae_k=e_k$ and every entry of $A-I_n$ outside row $k$ belongs
to $u_kR$.
Write $m=n-1$, $I=u_nR$ and $u'=(u_1,\ldots,u_m)$. Denote by
$\SL_m(R,I)$ the kernel of reduction modulo $I$ on $\SL_m(R)$.
A matrix fixing $e_n$ has the form
$A=\begin{pmatrix}B&0\\\rho&1\end{pmatrix}$.
For $B=I_m+u_nC$, the equality $uA=u$ is equivalent to
$u_n(u'C+\rho)=0$, and $\det A=\det B$.
Since $R$ is an integral domain, the matrices special with respect to
$n$ are precisely the matrices
\[
 L_n(B)=\begin{pmatrix}B&0\\-u'C&1\end{pmatrix},
 \qquad B=I_m+u_nC\in\SL_m(R,I).
\]
Projection onto the upper-left block is multiplicative and bijective
on these matrices. Therefore, $L_n$ is a group homomorphism.

\begin{proposition}\label{special:normalizer}
Every special matrix belongs to $H$.
\end{proposition}
\begin{proof}
By permuting the generators, it suffices to consider matrices special
with respect to $n$.
For distinct $i,j\in\{1,\ldots,m\}$ and $a\in R$, write
$T_{ij}(a)=I_m+aE_{ij}$, where $E_{ij}$ is the $m\times m$ matrix
unit. Let
$E=\{B\in\SL_m(R,I):L_n(B)\in H\}$,
and denote by $N$ the normalizer of $E$ in $\GL_m(R)$.
For $h\in R$, by equation~\eqref{special:one-column},
$L_n(T_{ij}(u_nh))=I_n+hv_{in}e_j^\T\in H$.
Therefore, $T_{ij}(a)\in E$ for every $a\in I$.

Let $\beta$ fix $x_n$ and be either an element of $\mathcal Q$
or an IA Chein automorphism. Write
\[
 A_\beta=\begin{pmatrix}M&0\\ *&1\end{pmatrix},
 \qquad M\in\GL_m(R),
\]
where $A_\beta=Q_\beta$ in the former case and $A_\beta=J(\beta)$
in the latter. For an IA automorphism write $f^\beta=f$ for $f\in R$.
Let $B\in\SL_m(R,I)$. Since $u_n^\beta=u_n$, the matrix
$A_\beta L_n(B)^\beta A_\beta^{-1}$ fixes $e_n$ and its upper-left
block is $MB^\beta M^{-1}\equiv I_m\pmod I$.
By Proposition~\ref{prelim:matrix} and Lemma~\ref{prelim:split},
this matrix belongs to $G$. By the description of special matrices,
$A_\beta L_n(B)^\beta A_\beta^{-1}=L_n(MB^\beta M^{-1})$.
Since $\beta\mathcal N\beta^{-1}=\mathcal N$, we obtain
\begin{equation}\label{special:normalizer-transport}
 ME^\beta M^{-1}=E,\qquad MN^\beta M^{-1}=N,
\end{equation}
where the second equality follows from the first by taking normalizers.

Let $S=K+I$, and denote by $\mathrm E_m(A)$ the group generated by
elementary matrices over a commutative ring $A$.
The kernel of $\mathrm E_m(S)\to\mathrm E_m(K)$ is generated by
$CT_{ij}(a)C^{-1}$ with $C\in\mathrm E_m(K)$ and $a\in I$.
Indeed, write $T_{ij}(\lambda+a)=T_{ij}(a)T_{ij}(\lambda)$,
where $\lambda\in K$ and $a\in I$, and move the constant factors
to the right. Their product is the reduction modulo $I$.
By equation~\eqref{special:normalizer-transport}, applied to the linear
automorphism with matrix $\operatorname{diag}(C,1)$, whose coefficient
substitution maps $I$ onto itself, each of these conjugates belongs to $E$.
Let $C\in\mathrm E_m(K)$ and $B\in E\subseteq\SL_m(S,I)$.
By the normality of $\mathrm E_m(S)$ in $\GL_m(S)$
\cite[Corollary~1.4]{Suslin}, we have $[C,B]\in\mathrm E_m(S)$.
Since $[C,B]\equiv I_m\pmod I$, we obtain $[C,B]\in E$.
Therefore, $\mathrm E_m(K)\subseteq N$.

For $s\in\{1,n\}$ consider the two automorphisms
\[
 \beta_s:x_3\longmapsto x_3+x_2x_s,
 \qquad
 \gamma_s:x_3\longmapsto x_3+[x_2,x_s],
\]
with all other generators fixed. The first is elementary polynomial
and the second is IA Chein. Both fix $x_n$, and $\beta_s$ is a linear
conjugate of $q$. Their matrices are
\[
 Q_{\beta_s}=I_n+(t_se_2+t_2e_s)e_3^\T,
 \qquad
 J(\gamma_s)=I_n+(u_se_2-u_2e_s)e_3^\T.
\]
Their upper-left blocks have the form $M=I_m+ce_3^\T$, where
$c\in R^m$, $c_3=0$ and $c_2$ is respectively $t_s$ or $u_s$.
Here the $e_i$ in the calculation with $M$ are standard columns of $I_m$.
Since $Me_1=e_1$ and $e_2^\T M^{-1}=e_2^\T-c_2e_3^\T$,
\[
 MT_{12}(1)M^{-1}=T_{12}(1)T_{13}(-c_2).
\]
Since $T_{12}(1)\in N$ has constant entries, by
equation~\eqref{special:normalizer-transport}, we obtain
$T_{13}(-c_2)\in N$. Therefore, $T_{13}(t_s),T_{13}(u_s)\in N$
for $s=1,n$.
Applying equation~\eqref{special:normalizer-transport} to coordinate
permutations fixing $x_n$, we obtain elementary matrices in $N$ with
coefficients $t_s,u_s$ for every $1\leq s<n$. The coefficients $t_n,u_n$
have already been obtained. Conjugating by determinant-one signed
permutation matrices in $\mathrm E_m(K)\subseteq N$ and taking inverses
when necessary, we obtain $T_{ij}(t_s),T_{ij}(u_s)\in N$ for every
$1\leq s\leq n$ and all distinct $i,j\in\{1,\ldots,m\}$.
For distinct $i,h,j$, consider the identities
\[
 T_{ij}(a+b)=T_{ij}(a)T_{ij}(b),\qquad
 [T_{ih}(a),T_{hj}(b)]=T_{ij}(ab).
\]
Since $m\geq3$ and the variables $t_s,u_s$, $1\leq s\leq n$,
generate $R$ over $K$, by these identities and
$\mathrm E_m(K)\subseteq N$, we obtain $\mathrm E_m(R)\subseteq N$.

Let $B\in\SL_m(R,I)$. By \cite[Corollary~6.7]{Suslin},
$\SL_m(R)=\mathrm E_m(R)$. In an elementary factorization of $B$,
write each coefficient in the form $a_0+a_1$, where
$a_0\in P[u_1,\ldots,u_m]$ and $a_1\in I$.
Since $T_{ij}(a_1)\in E$ and $E$ is normalized by $\mathrm E_m(R)$,
moving all factors $T_{ij}(a_1)$ to the left, we obtain $B=CD$,
where $C\in E$ and $D$ is the specialization of $B$ at $u_n=0$.
Since $B\equiv I_m\pmod I$, we have $D=I_m$. Therefore, $B\in E$.
\end{proof}

\begin{proof}[Proof of Theorem~\ref{main:IA}]
Identify $R=K[t_1,\ldots,t_n,u_1,\ldots,u_n]$ with the coefficient
ring $R_n=K[r_1,\ldots,r_n,d_1,\ldots,d_n]$ of
\cite{KofinasUmirbaevAssociative} by $r_i\mapsto t_i$, $d_i\mapsto u_i$.
Under this identification the constrained matrix groups and the special
matrices coincide. By equation~\eqref{special:one-column} and
Proposition~\ref{special:normalizer}, $H$ contains the one-column
matrices and all the special matrices used in the proofs of
\cite[Propositions~3.2 and 3.3]{KofinasUmirbaevAssociative}. Moreover,
by Lemma~\ref{prelim:split}, $H$ is invariant under simultaneous
permutations of the rows, columns and pairs of variables $(t_i,u_i)$.
Those proofs use only these properties of the subgroup. In particular,
if $1\leq s\leq n$ and $A\in G$ satisfies
$A\equiv I_n\pmod{(u_s,\ldots,u_n)R}$, there exists
$W\in H$ such that $W^{-1}A\equiv I_n\pmod{(u_s,\ldots,u_{n-1})R}$.
For $s=n$ the latter ideal is zero. For every $A\in G$, the columns of
$A-I_n$ lie in $\partial(J)=\sum_{j<k}Rv_{jk}$ by Lemma~\ref{prelim:module}
and Proposition~\ref{prelim:matrix}. Hence
$A\equiv I_n\pmod{(u_1,\ldots,u_n)R}$. Using simultaneous permutations
to eliminate $u_n,\ldots,u_1$ successively, we obtain $A\in H$.
Therefore, $G=H$ and,
by Proposition~\ref{prelim:matrix}, $\mathcal N=\IAut(Q_n)$.
Since $\mathcal Q\subseteq\TAut(Q_n)$, every IA automorphism is almost tame.
\end{proof}

\begin{corollary}\label{conseq:preimage}
For an arbitrary field $K$ and $n\geq4$, let
$\pi:\Aut(Q_n)\to\Aut(P)$ be the polynomial quotient map. Then
\[
\begin{aligned}
 \ATAut(Q_n)&=\pi^{-1}(\TAut(P))=\IAut(Q_n)\rtimes\TAut(P),\\
 \ATAut_0(Q_n)&=\IAut(Q_n)\rtimes\TAut_0(P).
\end{aligned}
\]
\end{corollary}
\begin{proof}
Since the polynomial images of Chein automorphisms are elementary and
every elementary polynomial automorphism lifts to an elementary Poisson
automorphism, we have $\pi(\ATAut(Q_n))=\TAut(P)$.
By Theorem~\ref{main:IA}, $\IAut(Q_n)\subseteq\ATAut(Q_n)$.
Therefore, by Lemma~\ref{prelim:split}, we obtain the first assertion.
Since every IA automorphism preserves augmentation, intersecting with
$\Aut_0(Q_n)$, we obtain the second.
\end{proof}

\begin{remark}
In rank two, let $w=[x_1,x_2]$ and $v=(u_2,-u_1)^\T$. By
Lemma~\ref{prelim:module}, $J=Rw$ and $\ker u=Rv$. By
Proposition~\ref{prelim:matrix}, every IA automorphism has a Jacobian
matrix of the form $I_2+v(a,b)$, where $a,b\in R$ and
$au_2-bu_1=0$. Since $u_1,u_2$ are relatively prime in $R$, there is
a unique $h\in R$ such that $a=u_1h$ and $b=u_2h$. Therefore,
\[
 \IAut(Q_2)\simeq\{I_2+hvu:h\in R\}\simeq(R,+),
\]
where the second isomorphism follows from $uv=0$. The automorphism
corresponding to $h$ maps $x_i$ to $x_i+hu_iw$ for $i=1,2$.
Taking $h=1$, we obtain a nonidentity IA automorphism. By
Lemma~\ref{prelim:chein}, every IA Chein automorphism of $Q_2$ is the
identity. Moreover, every Chein automorphism of $Q_2$ is a polynomial lift.
Therefore, $\ATAut(Q_2)\cap\IAut(Q_2)=\{\id\}$, and
Theorem~\ref{main:IA} does not extend to rank two.
\end{remark}

\section{Generation of tame and almost tame automorphisms}
\subsection{Tame automorphisms}\label{gen:sec:tame}

\begin{remark}\label{prelim:augmentation}
Over an arbitrary field, the augmentation-preserving Chein automorphisms
generate $\ATAut(Q_n)\cap\Aut_0(Q_n)$, and the augmentation-preserving
elementary automorphisms generate $\TAut(Q_n)\cap\Aut_0(Q_n)$.
Indeed, for $a\in K^n$ let $\rho_a$ denote the translation
$x_i\mapsto x_i+a_i$. Given a Chein automorphism $\theta$, set
$b_i=\overline{\theta(x_i)}(a)$ for $1\leq i\leq n$.
Then $\rho_a\theta=\theta_0\rho_b$, where
$\theta_0(x_i)=\rho_a\theta(x_i)-b_i$. The automorphism $\theta_0$
preserves augmentation and fixes every generator fixed by $\theta$.
If $\theta$ is elementary, then so is $\theta_0$. Moving translations
to the right in a product of Chein or elementary automorphisms, we
obtain a product of augmentation-preserving factors followed by a
translation, which is trivial if the original product preserves augmentation.
\end{remark}

Throughout this and the following subsection,
$\operatorname{char}K=0$ and $n\geq4$. By Lemma~\ref{prelim:chein},
the five IA maps introduced in Section~1 are automorphisms.

\begin{proposition}\label{gen:tame}
The augmentation-preserving tame subgroup satisfies
$\TAut_0(Q_n)=\langle\GL_n(K),\epsilon,\sigma\rangle$.
\end{proposition}

\begin{proof}
Let $\mathcal H_0$ denote the group on the right. Scalar multiples of
an elementary increment are obtained by scaling the target coordinate.
By polarizing the square in $\epsilon$, we obtain $C_i(x_jx_k)\in\mathcal H_0$
for distinct $i,j,k$. For $a\geq3$, by direct substitution, we have
\[
 [C_k(x_j^{a-1}),C_i(x_jx_k)]=C_i(x_j^a).
\]
By induction, $C_i(x_j^a)\in\mathcal H_0$ for every $a\geq1$.
Since powers of linear forms span each homogeneous component of a
polynomial algebra in characteristic zero, $C_i(p)\in\mathcal H_0$
for every polynomial $p$ in the source variables with $p(0)=0$.

For distinct $i,a,b$ and $r\geq0$, write $m_r=[x_a,x_b]u_b^r$.
By conjugating $\sigma$ by permutations, we obtain $C_i(m_0)\in\mathcal H_0$.
For $r\geq1$, choose $j\notin\{i,a,b\}$. Both $C_j(m_{r-1})$ and
$C_i([x_j,x_b])$ fix $m_{r-1}$. By direct substitution, we have
\[
 [C_j(m_{r-1}),C_i([x_j,x_b])]=C_i(m_r).
\]
By induction, $C_i(m_r)\in\mathcal H_0$.

For $r\geq0$, linear forms $a,b,z,z_0,\ldots,z_r,c_1,\ldots,c_r$
in the source generators and $m\in M_n'$, write $R_z(m)=[m,z]$ and define
\[
 S(a;z_0,\ldots,z_r)
 =
 \sum_{\ell=0}^r[a,z_\ell]\prod_{\substack{0\leq j\leq r\\j\ne\ell}}R_{z_j}.
\]
This is a polarization of $[a,z]R_z^r$. By commutativity of the right
adjoints on the derived ideal and the Jacobi identity, we have
\[
 S(a;b,c_1,\ldots,c_r)-S(b;a,c_1,\ldots,c_r)
 =(r+2)[a,b]R_{c_1}\cdots R_{c_r}.
\]
The two distinguished terms contribute twice the word on the right.
By the Jacobi identity, $[a,c_\ell]R_b-[b,c_\ell]R_a=[a,b]R_{c_\ell}$.
Thus each of the remaining $r$ differences equals the same word.
After division by $r+2$, the derived Lie algebra on the source variables
is spanned by linear substitutions of the $m_r$. Therefore, all elementary
Lie maps belong to $\mathcal H_0$.

Finally, a general elementary increment in $J$ is a sum of terms $pm$,
with $p$ a source polynomial and $m$ a derived Lie word in the sources.
By polarization, we express $m$ as a sum of words of the form
$[a,b]R_b^r$. For each nonzero summand, the linear forms $a,b$ are
linearly independent and can be extended to a basis of the space of
source generators. By a linear change of source generators, transforming
$p$ by the same change, we may assume that the word involves only two
generators. Since $n\geq4$,
choose a third source generator $x_j$ and a polynomial $F$, independent
of the target $x_i$, such that
$\partial F/\partial x_j=p$ and $F(0)=0$. Then
\[
 [C_j(m),C_i(F)]
 =C_i\bigl(F(x_j+m)-F(x_j)\bigr)=C_i(pm).
\]
Both maps fix $m$, and $m^2=0$, so the displayed substitution has no
higher Taylor terms. The polynomial antiderivative exists in
characteristic zero. Therefore, every augmentation-preserving
elementary automorphism belongs to $\mathcal H_0$. By Remark~\ref{prelim:augmentation}, we obtain the assertion.
\end{proof}

\subsection{IA Chein automorphisms}\label{gen:sec:polynomial}

Set
$\mathcal H=\langle\GL_n(K),\epsilon,\sigma,\rho,\tau,\alpha,\chi\rangle$.
By Proposition~\ref{gen:tame}, $\TAut_0(Q_n)\subseteq\mathcal H$.

\begin{lemma}\label{gen:hamiltonian}
Write $x=x_1$, $y=x_4$ and $c=[x_2,x_3]$. For every
$F\in K[x,y]$, the map
\[
 x\longmapsto x+c\frac{\partial F}{\partial y},\qquad
 y\longmapsto y-c\frac{\partial F}{\partial x}
\]
fixing the other generators is tame.
\end{lemma}

\begin{proof}
The IA maps with increment pairs $(cP,cQ)$, where $P,Q\in K[x,y]$,
fix $c$ and all its polynomial multiples on $J$. Therefore, their increment pairs
add under composition. Decompose $F$ into homogeneous components and
polarize each component into powers of linear forms. For
$F=(ax+by)^r$, where $a,b\in K$, $(a,b)\ne(0,0)$ and $r\geq1$, the increment pair is
$cr(b,-a)(ax+by)^{r-1}$.
Since the linear form $ax+by$ is constant in the direction $(b,-a)$,
by a linear change of $x,y$ fixing the other generators, we obtain an
elementary automorphism. Constants in $F$ contribute zero. Adding the
increment pairs, we obtain the assertion.
\end{proof}

\begin{proposition}\label{gen:polynomial-coefficients}
For every $p\in K[t_1,\ldots,t_n]$ and every triple of distinct indices,
$T_{i;jk}(p)$ belongs to $\mathcal H$.
\end{proposition}

\begin{proof}
Use $x,y,c$ from Lemma~\ref{gen:hamiltonian}. We first establish that
$C_x(x^ac)\in\mathcal H$ for every $a\geq0$. The cases $a=0,1,2$ are $\sigma,\rho,\alpha$.
The map $C_y(y^2c)$ is a permutation conjugate of $\alpha$. For
$m\geq1$, let $g_m=C_y(x^m)$, an elementary polynomial map. By direct
substitution, we have
$g_mC_y(y^2c)g_m^{-1}=C_y((y+x^m)^2c)$.
Composing with the inverses of $C_y(y^2c)$ and the elementary map
$C_y(x^{2m}c)$, and conjugating by $x_2\mapsto\tfrac12x_2$, we obtain
$C_y(x^myc)\in\mathcal H$.
By Lemma~\ref{gen:hamiltonian} with $F=x^{m+1}y$, the automorphism
with increment pair $c(x^{m+1},-(m+1)x^my)$ is tame and belongs to
$\mathcal H$. Composing it with $C_y(x^myc)^{m+1}$, we obtain
$C_x(x^{m+1}c)\in\mathcal H$.

Conjugating $C_1(x_1^ac)$ by $x_1\mapsto x_1+\ell$, where $\ell$ is a
linear form in $x_2,\ldots,x_n$, we obtain $C_1((x_1+\ell)^ac)$.
Scalar multiples of these increments are obtained by scaling $x_2$
before conjugation. By interpolation in $\lambda$ in
$(x_1+\lambda\ell)^a$, we obtain the increments $x_1^{a-b}\ell^bc$,
$0\leq b\leq a$. Since the powers $\ell^b$ span the homogeneous source
polynomials of degree $b$, by Lemma~\ref{prelim:chein}, we obtain
$C_1(pc)\in\mathcal H$ for every $p\in P$. By permuting the generators,
we obtain the assertion.
\end{proof}

\begin{lemma}\label{gen:external-induction}
Let $K$ be an arbitrary field. Suppose that $n\geq5$, or that
$n=4$ and $\operatorname{char}K\ne3$. Let $d\geq1$. Suppose that a subgroup $\mathcal K\leq\Aut(Q_n)$ contains
$\GL_n(K)$ and all $T_{i;jk}(p u^\beta)$, for distinct $i,j,k$,
arbitrary $p\in P$, and $|\beta|<d$. Then it contains all these
maps with $|\beta|=d$ having a factor $u_s$ with $s\ne i$.
\end{lemma}

\begin{proof}
Suppose that there exists $\ell\notin\{i,j,k,s\}$. Write $a=pu^\beta/u_s$
and $h=ac_{jk}$. By the induction hypothesis, $T_{\ell;jk}(a)$ and
$C_i([x_\ell,x_s])$ belong to $\mathcal K$. Both fix $h$ by
Lemma~\ref{prelim:linearity}, and the first changes $[x_\ell,x_s]$ by
$[h,x_s]=u_sh$. By direct substitution, we have
\[
 [T_{\ell;jk}(a),C_i([x_\ell,x_s])]=T_{i;jk}(au_s).
\]
Such $\ell$ always exists when $n\geq5$, and also when $n=4$ and
$s\in\{j,k\}$.

For the remaining rank-four case, by permuting the generators we may
assume that $i=1$, $(j,k)=(2,3)$ and $s=4$. Write the coefficient in the
form $qu_4$, where $q$ is homogeneous of adjoint degree $d-1$. By the
preceding case, $C_1(qu_2c_{23})$ and $C_1(qu_3c_{23})$ belong to
$\mathcal K$.
Conjugating $C_1(q^{g^{-1}}u_2c_{23})$ by $g:x_2\mapsto x_2+x_4$,
we obtain $C_1(q(u_2+u_4)(c_{23}+c_{43}))\in\mathcal K$.
Cancelling the terms $qu_2c_{23}$ and $qu_4c_{43}$, which belong to
the preceding case, and applying the analogous calculation with
$x_3\mapsto x_3+x_4$ and the inverse coefficient substitution, we obtain
\[
\begin{aligned}
 C_1\bigl(q(u_4c_{23}+u_2c_{43})\bigr)&\in\mathcal K,\\
 C_1\bigl(q(u_4c_{23}+u_3c_{24})\bigr)&\in\mathcal K.
\end{aligned}
\]
By the Jacobi identity, $u_2c_{43}+u_3c_{24}=u_4c_{23}$.
Adding the two increments, we obtain $C_1(3qu_4c_{23})\in\mathcal K$.
Applying the same construction to $q/3$, we obtain the required map.
\end{proof}

\begin{corollary}\label{gen:external-degree-one}
For $p\in P$, distinct $i,j,k$ and $s\ne i$,
$T_{i;jk}(pu_s)\in\mathcal H$.
\end{corollary}

\begin{proof}
Apply Lemma~\ref{gen:external-induction} with $d=1$ and
Proposition~\ref{gen:polynomial-coefficients}.
\end{proof}

\begin{proposition}\label{gen:target-degree-one}
For every $p\in P$ and distinct $i,j,k$,
$T_{i;jk}(pu_i)\in\mathcal H$.
\end{proposition}

\begin{proof}
By permuting the generators, it suffices to consider $(i,j,k)=(1,2,3)$.
Write $x=x_1$, $y=x_4$, $c=c_{23}$, $r=[c,x]$ and $s=[c,y]$.
By Lemma~\ref{prelim:linearity}, every IA map fixing $x_2,x_3$ fixes
$c,r,s$. Therefore, IA maps fixing $x_2,x_3$ with increments in their
$P$-span compose by addition of increments.
By Corollary~\ref{gen:external-degree-one}, $C_x(ps),C_y(pr)\in\mathcal H$
for every $p\in P$. Conjugating $C_x(qs)$ by $g:y\mapsto y+x$, with
$q^g=p$, we obtain the increment pair $(p(r+s),-p(r+s))$.
Subtracting $(ps,-pr)$, we obtain
$C_x(pr)C_y(-ps)\in\mathcal H$ for every $p\in P$.

The map $C_y(ys)$ is a permutation conjugate of $\chi$. For $m\geq1$,
let $g_m=C_y(x^m)$. By the Leibniz rule, we have
\[
 g_m C_y(ys)g_m^{-1}
 =
 C_y\bigl((y+x^m)(s+m x^{m-1}r)\bigr).
\]
Cancelling $C_y(ys)$ and the map $C_y(m x^{m-1}(y+x^m)r)$, which
belongs to $\mathcal H$ by Corollary~\ref{gen:external-degree-one},
we obtain $C_y(x^m s)\in\mathcal H$. Composing this map with
$C_x(x^m r)C_y(-x^m s)$, we obtain $C_x(x^m r)\in\mathcal H$.
The case $m=0$ is $\tau$.

Finally, for $a\geq0$ and a linear form $\ell$ in $x_2,\ldots,x_n$,
conjugation by $x_1\mapsto x_1+\ell$ changes the increment $x_1^a r$ into
$(x_1+\ell)^a\bigl(r+[c,\ell]\bigr)$.
By Corollary~\ref{gen:external-degree-one}, we can cancel the terms
involving $[c,\ell]$. By the interpolation argument in
Proposition~\ref{gen:polynomial-coefficients}, we obtain
$T_{1;23}(pu_1)\in\mathcal H$ for every $p\in P$.
\end{proof}

\begin{proposition}\label{gen:all-coefficients}
For every $f\in R$ and distinct $i,j,k$, the IA Chein map
$T_{i;jk}(f)$ belongs to $\mathcal H$.
\end{proposition}

\begin{proof}
By Lemma~\ref{prelim:chein}, it suffices to treat $f=pu^\beta$ with
$p\in P$ and $\beta\in\mathbb Z_{\geq0}^n$.
We induct on the adjoint degree $d=|\beta|$. For $d=0$, we use
Proposition~\ref{gen:polynomial-coefficients}, and for $d=1$,
Corollary~\ref{gen:external-degree-one} and
Proposition~\ref{gen:target-degree-one}.
For $d\geq2$, by Lemma~\ref{gen:external-induction}, every degree-$d$
map with an external adjoint factor belongs to $\mathcal H$.
By permuting the generators, it remains to obtain $T_{1;23}(pu_1^d)$.
Let $g:x_4\mapsto x_4+x_1$
and choose $q$ with $q^g=p$. By the external-factor case,
$A=T_{1;23}(qu_1^{d-1}u_4)\in\mathcal H$. By direct substitution, the
increments of $gAg^{-1}$ in coordinates $1,4$ are $h,-h$, where
$h=pu_1^{d-1}(u_4+u_1)c_{23}$. Since $d\geq2$, by the external-factor
case, the maps
$T_{1;23}(pu_1^{d-1}u_4)$, $T_{4;23}(-pu_1^{d-1}u_4)$ and
$T_{4;23}(-pu_1^d)$ belong to $\mathcal H$. Cancelling their increments,
we obtain $T_{1;23}(pu_1^d)\in\mathcal H$.
\end{proof}

\subsection{Generation modulo linear automorphisms}
\label{gen:sec:compression}\label{gen:positive-characteristic-section}

Assume first that $n\geq4$ and $\operatorname{char}K=0$. By
Proposition~\ref{gen:all-coefficients} and Lemma~\ref{prelim:chein},
every IA Chein automorphism belongs to $\mathcal H$. Since
$\mathcal Q\subseteq\TAut_0(Q_n)\subseteq\mathcal H$, by
Theorem~\ref{main:IA} we obtain $\IAut(Q_n)\subseteq\mathcal H$.
By Corollary~\ref{conseq:preimage} and Proposition~\ref{gen:tame},
$\ATAut_0(Q_n)\subseteq\mathcal H$. The reverse inclusion follows
from the definition of $\mathcal H$. We obtain the second
assertion of Theorem~\ref{main:finite}.

Write $c=[x_2,x_3]$ and $c'=[x_2,x_4]$. We follow the method of
\cite[Proposition~8.6]{KofinasUmirbaevAssociative}.

\begin{proposition}\label{gen:compression-characteristic}
Let $n\geq4$ and $\operatorname{char}K\ne2$. Then $\Theta$ is an
augmentation-preserving automorphism and
\[
 \langle\GL_n(K),\Theta\rangle
 =\langle\GL_n(K),\epsilon,\sigma,\rho,\tau,\alpha,\chi\rangle.
\]
No assumption on the cardinality of $K$ is required.
\end{proposition}

\begin{proof}
Write
\[
 \mathcal A=C_1((1+x_1+x_1^2)c),\qquad
 \mathcal B=C_1((1+x_1)[c',x_1]),\qquad
 \zeta=\mathcal A\mathcal B.
\]
By Lemma~\ref{prelim:chein}, $\mathcal A=\sigma\rho\alpha$ and
$\mathcal B$ is the product of the conjugates of $\tau,\chi$ by the
transposition of $x_3,x_4$. Since $\Theta=\zeta\epsilon$, we obtain
the inclusion from left to right. In particular, $\Theta$ is an
automorphism in arbitrary characteristic.
For the reverse inclusion, write
$\mathcal K=\langle\GL_n(K),\Theta\rangle$.
Let $s$ negate $x_3,x_4$ and fix the other generators. It fixes
$\epsilon$ under conjugation and sends $\zeta$ to $\zeta^{-1}$.
Therefore,
\[
 \Theta(s\Theta s^{-1})^{-1}
 =\zeta\epsilon(\zeta^{-1}\epsilon)^{-1}
 =\zeta^2.
\]
By conjugating $\zeta^2$ by $x_2\mapsto\tfrac12x_2$, we obtain
$\zeta\in\mathcal K$: its coefficients depend only on $x_1$, and each
bracket factor contains $x_2$ once. Therefore,
$\epsilon=\zeta^{-1}\Theta\in\mathcal K$. If $s_3$ negates only
$x_3$, then $s_3\zeta s_3^{-1}=\mathcal A^{-1}\mathcal B$ and
\[
 \zeta(s_3\zeta s_3^{-1})^{-1}=\mathcal A^2,\qquad
 \zeta(s_3\zeta s_3^{-1})=\mathcal B^2.
\]
By conjugating both squares by $x_2\mapsto\tfrac12x_2$, we obtain
$\mathcal A,\mathcal B\in\mathcal K$.

Set $x=x_1$ and $y=x_4$. Let $r$ negate $x$. Then
\[
 r\mathcal A r^{-1}=C_x((-1+x-x^2)c),\qquad
 \mathcal A(r\mathcal A r^{-1})=C_x(2xc).
\]
By scaling $x_2$ by $1/2$, we obtain $\rho=C_x(xc)\in\mathcal K$, and hence
$D=\mathcal A\rho^{-1}=C_x((1+x^2)c)\in\mathcal K$.
For $s_\pm:x\mapsto x\pm y$, write $D_\pm=s_\pm Ds_\pm^{-1}$.
Then
$D_\pm=C_x((1+x^2\pm2xy+y^2)c)$,
and by Lemma~\ref{prelim:chein}, we obtain
\[
 D_+D_-^{-1}=C_x(4xyc),\qquad
 D_+D_-D^{-2}=C_x(2y^2c).
\]
By suitable nonzero scalings of $x_2$, we obtain $X=C_x(xyc)$ and
$Y=C_x(y^2c)$ in $\mathcal K$. By interchanging $x,y$, we obtain
$X'=C_y(xyc)$ and $Y'=C_y(x^2c)$.

Let $\beta:y\mapsto y+x$. By direct substitution, we obtain the
increment pair $((xy+x^2)c,-(xy+x^2)c)$ for $\beta X\beta^{-1}$ in
the coordinates $x,y$. Every IA map considered here fixes $c$ and acts $R$-linearly
on $J$, so these pairs add under composition. Thus
\[
 \beta X\beta^{-1}X^{-1}X'Y'=C_x(x^2c)=\alpha\in\mathcal K,
 \qquad \sigma=D\alpha^{-1}\in\mathcal K.
\]
By conjugating $\mathcal B$ by $r$, we obtain $C_x((1-x)[c',x])$.
By multiplying this map and its inverse by $\mathcal B$, and then
conjugating by $x_2\mapsto\tfrac12x_2$, we obtain $C_x([c',x])$ and
$C_x(x[c',x])$. By interchanging $x_3,x_4$, we obtain
$\tau,\chi\in\mathcal K$.
\end{proof}

In characteristic zero, by Proposition~\ref{gen:compression-characteristic}
and the equality established above, we obtain the remaining generation
assertion of Theorem~\ref{main:finite}.
Since $\epsilon$ is nonlinear, at least one additional generator is
necessary. The full almost tame group is generated by its
augmentation-preserving subgroup and the translations. By conjugating
$x_1\mapsto x_1+1$ by linear automorphisms, we obtain every nontrivial
translation.

\begin{proposition}\label{gen:positive-characteristic}
Let $n\geq4$ and $\operatorname{char}K=p>0$. The elementary
Poisson automorphism
$C_1\left(\prod_{j=2}^n x_j^{p-1}\right)$
belongs to neither
\[
 \langle\GL_n(K),\epsilon,\sigma,\rho,\tau,\alpha,\chi\rangle
 \quad\text{nor}\quad
 \langle\GL_n(K),\Theta\rangle.
\]
These exclusions remain valid after adjoining all translations.
In particular, none of the specified generating sets in
Theorem~\ref{main:finite} generates the indicated group in positive
characteristic.
\end{proposition}

\begin{proof}
The polynomial images of $\epsilon$ and $\Theta$ are both the
elementary automorphism $e:t_1\mapsto t_1+t_2^2$, fixing the remaining
variables, whereas $\sigma,\rho,\tau,\alpha,\chi$ induce the identity
on $P$. In the proof of \cite[Proposition~8.11]{KofinasUmirbaevAssociative},
it was established that the elementary polynomial automorphism
$t_1\mapsto t_1+\prod_{j=2}^n t_j^{p-1}$,
fixing the remaining variables, does not belong to
$\langle\GL_n(K),e\rangle$, even after adjoining all translations.
Therefore, we obtain the assertion.
\end{proof}

\begin{remark}
In odd positive characteristic, by
Proposition~\ref{gen:compression-characteristic}, the two specified
subgroups coincide, and by Proposition~\ref{gen:positive-characteristic},
they are proper subgroups of $\ATAut_0(Q_n)$. The latter proposition
does not exclude other finite generating sets.
\end{remark}

\section{The coefficient algebra and the refined Fox Jacobian matrix}
\label{trace:coefficient-section}\label{trace:jacobian-section}

Throughout this and the following section, $K$ is an arbitrary field and
$n\geq2$.

Let $\mathfrak g$ be the two-step nilpotent Lie algebra with basis
$T_i,H_i$, $1\leq i\leq n$, and central elements $B_{ij},C_{ij}$,
$1\leq i<j\leq n$, with brackets
\[
 [T_i,T_j]=0,\qquad [H_i,T_j]=B_{ij},\qquad [H_i,H_j]=C_{ij},
\]
where $B_{ji}=-B_{ij}$, $C_{ji}=-C_{ij}$, and $B_{ii}=C_{ii}=0$.
Let $\mathcal E$ be the ideal generated by the $B_{ij},C_{ij}$ in the
universal enveloping algebra $U(\mathfrak g)$, and define
\[
 \mathcal A=U(\mathfrak g)/\langle H_1\mathcal E,\ldots,H_n\mathcal E\rangle.
\]
Let $\mathcal I$ be the image of $\mathcal E$ in $\mathcal A$.
By construction, $H_i\mathcal I=0$ and
$[\mathcal A,\mathcal A]\subseteq\mathcal I$. For $z=B_{k\ell}$ or $C_{k\ell}$, by centrality of $z$, we have
$B_{ij}z=[H_iz,T_j]=0$ and $C_{ij}z=[H_iz,H_j]=0$.
Thus $\mathcal I^2=0$. For every $a,b\in\mathcal A$, we have
$[az,b]=[a,b]z=0$. Therefore, $\mathcal I$ is central.

\begin{lemma}\label{trace:normal-form}
There are natural identifications
\[
 \mathcal A/\mathcal I
 =S:=K[T_1,\ldots,T_n,H_1,\ldots,H_n],
 \qquad
 \mathcal I\simeq\Omega^2\oplus\Omega^2.
\]
In the second identification, $p(T)B_{ij}$ corresponds to
$(p(t)\,dt_i\wedge dt_j,0)$, and $p(T)C_{ij}$ corresponds to
$(0,p(t)\,dt_i\wedge dt_j)$.
\end{lemma}

\begin{proof}
By the Poincar\'e--Birkhoff--Witt theorem, the ordered monomials in the
$T_i,H_i,B_{ij},C_{ij}$, taken in this order, form a basis of
$U(\mathfrak g)$. Thus $U(\mathfrak g)/\mathcal E=S$ and
$\mathcal E/\mathcal E^2$ is a free $S$-module with basis the images
of the $B_{ij},C_{ij}$, $i<j$. Since $\mathcal E^2$ maps to zero in
$\mathcal A$, the ideal $\mathcal I$ is the quotient of this module
by $(H_1,\ldots,H_n)(\mathcal E/\mathcal E^2)$. Therefore, the ordered
monomials in the $T_i,H_i$, together with the elements
$T^\alpha B_{ij},T^\alpha C_{ij}$, where $i<j$ and
$\alpha\in\mathbb Z_{\geq0}^n$, form a basis of $\mathcal A$.
\end{proof}

By the presentation of $J$ in the proof of Lemma~\ref{prelim:module},
the quotient $J/(u_1,\ldots,u_n)J$ is a free $P$-module with basis the
images of the $c_{ij}$, $i<j$. Identifying these images with
$dt_i\wedge dt_j$, denote by $s:J\to\Omega^2$ the resulting
projection. Thus $s(pc_{ij})=p(t)\,dt_i\wedge dt_j$ and
$s(pu_kc_{ij})=0$ for $p\in P$.
For $\xi\in\Omega^2$, write $B(\xi)$ and $C(\xi)$ for its images in the
two summands of $\mathcal I$. For $f=a+j\in P\oplus J$ define
\[
 m_f=a(T)+B(s(j)),\qquad
 h_f=\sum_i\frac{\partial a}{\partial t_i}(T)H_i+C(s(j)).
\]
Since $H_i\mathcal I=\mathcal I^2=0$, we have $h_f\mathcal I=0$ for
every $f\in Q_n$.

\begin{lemma}\label{trace:envelope}
For all $f,g\in Q_n$,
\[
\begin{aligned}
 m_{fg}&=m_fm_g,\qquad [m_f,m_g]=0,\\
 h_{fg}&=m_fh_g+m_gh_f,\\
 m_{[f,g]}&=[h_f,m_g]=B(d\bar f\wedge d\bar g),\\
 h_{[f,g]}&=[h_f,h_g]=C(d\bar f\wedge d\bar g).
\end{aligned}
\]
Moreover, $m_f,h_f\in\mathcal I$ for every $f\in J$.
\end{lemma}

\begin{proof}
Write $f=a+j$ and $g=b+k$, with $a,b\in P$ and $j,k\in J$.
Since $J^2=0$, we have $s(fg-ab)=a\,s(k)+b\,s(j)$.
By the definitions of $m_f,h_f$, the polynomial product rule and the
identities $\mathcal I^2=H_i\mathcal I=0$, we obtain
$m_{fg}=m_fm_g$ and $h_{fg}=m_fh_g+m_gh_f$.
Since the $T_i$ commute and $\mathcal I$ is central, $[m_f,m_g]=0$.

By the Leibniz rule, for $a\in P$ and $j\in J$,
$[a,j]=-\sum_i\frac{\partial a}{\partial t_i}u_i j \in(u_1,\ldots,u_n)J$.
Since $[J,J]=0$, we obtain $s([f,g])=s([a,b])=da\wedge db$.
By the defining commutator relations of $\mathcal A$,
\[
 [h_f,m_g]=B(da\wedge db),\qquad [h_f,h_g]=C(da\wedge db).
\]
In the second calculation, the terms arising from commuting polynomial
coefficients past the $H_i$ vanish by $B_{ij}H_k=0$. Therefore,
$m_{[f,g]}=[h_f,m_g]$ and $h_{[f,g]}=[h_f,h_g]$.
Finally, $m_f,h_f\in\mathcal I$ for $f\in J$ by definition.
\end{proof}

Consider the $K$-linear column derivative $D$, with coefficients on the
right, determined by $D(a)=0$ for $a\in K$ and
\[
 \begin{aligned}
 D(x_i)&=e_i,\\
 D(fg)&=D(f)m_g+D(g)m_f,\\
 D([f,g])&=D(f)h_g-D(g)h_f.
 \end{aligned}
\]
Write $D_i(f)$ for the $i$th entry of $D(f)$.

\begin{lemma}\label{trace:derivative-well-defined}
The preceding rules define a $K$-linear map $D:Q_n\to\mathcal A^n$.
Modulo $\mathcal I$, the
restriction of $D$ to $J$ coincides with the map $\partial:J\to R^n$
of Lemma~\ref{prelim:module}, under the identification $R\simeq S$ given
by $t_i\mapsto T_i$, $u_i\mapsto H_i$. For the row $H=(H_1,\ldots,H_n)$
and every $f\in Q_n$, we have $HD(f)=h_f$.
\end{lemma}

\begin{proof}
First consider the derivative rules on the free unital Poisson algebra,
with the coefficient maps $m_f,h_f$ evaluated through the canonical
projection onto $Q_n$. By Lemma~\ref{trace:envelope}, the product rule
respects commutativity and associativity. The unit relation is respected
by $D(1)=0$ and $m_1=1$. The derivative of $[f,f]$ is zero. In the differentiated Jacobi identity, the coefficient of $D(f)$
is $[h_g,h_k]-h_{[g,k]}=0$, and the other coefficients vanish similarly.

Applying the derivative rules to $[f,gk]=[f,g]k+g[f,k]$, we obtain
equality of the coefficients of $D(g)$ and $D(k)$ by
Lemma~\ref{trace:envelope}. The remaining equality is
$m_gh_k+m_kh_g=h_gm_k+h_km_g$,
which follows from $[h_g,m_k]+[h_k,m_g]=0$.

Since $h_f\mathcal I=0$, by the bracket rule, $D([f,g])\mathcal I=0$.
By Lemma~\ref{trace:envelope}, the coefficient maps of brackets take
values in $\mathcal I$. Therefore, the derivatives of $[f,g][k,\ell]$
and $[[f,g],[k,\ell]]$ vanish. Their coefficient maps also vanish.
By the product and bracket rules, the derivative vanishes on the
Poisson ideal generated by these relations. Therefore, $D$ descends
to $Q_n$.

Denote reduction modulo $\mathcal I$ by a bar. For $j\in J$, by the
derivative rules we have
\[
 \overline{D(x_i j)}=T_i\overline{D(j)},\qquad
 \overline{D([j,x_i])}=H_i\overline{D(j)}.
\]
Since $\overline{D(c_{jk})}=H_ke_j-H_je_k$, the restriction of
$\overline D$ to $J$ coincides with $\partial$ under the identification
$R\simeq S$.

The identity $HD(f)=h_f$ holds on scalars and generators. If it holds
for $f$ and $g$, then $HD([f,g])=[h_f,h_g]=h_{[f,g]}$. For products,
by the relation $[h_f,m_g]+[h_g,m_f]=0$, we obtain
$HD(fg)=h_fm_g+h_gm_f=m_fh_g+m_gh_f=h_{fg}$.
\end{proof}

For an endomorphism $\beta$ of $Q_n$, write $\bar\beta_i$ for the
polynomial image of $\beta(x_i)$, and let $\mathcal J(\beta)$ denote
the matrix with columns $D(\beta(x_i))$. For every IA endomorphism
$\phi$, by Lemma~\ref{trace:derivative-well-defined}, we have
$\mathcal J(\phi)\bmod\mathcal I=J(\phi)$ under the identification
$R\simeq S$.

\begin{lemma}\label{trace:chain-rule}
For every endomorphism $\beta$ of $Q_n$, the assignments
$\widehat\beta(T_i)=m_{\beta(x_i)}$ and $\widehat\beta(H_i)=h_{\beta(x_i)}$
extend uniquely to an endomorphism of $\mathcal A$ preserving
$\mathcal I$. For endomorphisms $\alpha,\beta$ of $Q_n$,
$\widehat{\alpha\beta}=\widehat\alpha\widehat\beta$.
Under the identification $\mathcal I\simeq\Omega^2\oplus\Omega^2$,
the restriction of $\widehat\beta$ to $\mathcal I$ coincides with the
pullback by the induced polynomial endomorphism, acting on each
summand separately. For every $f\in Q_n$,
\[
 D(\alpha(f))=\mathcal J(\alpha)\widehat\alpha(D(f)).
\]
In particular,
$\mathcal J(\alpha\beta)=\mathcal J(\alpha)\widehat\alpha(\mathcal J(\beta))$.
If $\beta$ is an automorphism, then $\mathcal J(\beta)$ is invertible.
\end{lemma}

\begin{proof}
By Lemma~\ref{trace:envelope}, the prescribed images of the $T_i$
commute, and the commutators of the prescribed images of $H_i,T_j$
and $H_i,H_j$ are $B(d\bar\beta_i\wedge d\bar\beta_j)$ and
$C(d\bar\beta_i\wedge d\bar\beta_j)$, respectively. Define
$\widehat\beta(B_{ij})$ and $\widehat\beta(C_{ij})$ to be these elements.
They belong to the central ideal $\mathcal I$ and satisfy the required
skew-symmetry and alternation relations. Since
$h_{\beta(x_i)}\mathcal I=0$, all defining relations of $\mathcal A$
are preserved. Since $\mathcal A$ is generated by the $T_i,H_i$, the
extension is unique.

Since $\mathcal I^2=0$, multiplication of an element of $\mathcal I$ by
$\widehat\beta(p(T))$ coincides with multiplication by
$p(\bar\beta_1(T),\ldots,\bar\beta_n(T))$. Therefore, $\widehat\beta$
acts on both summands of $\mathcal I$ by polynomial pullback.

By induction on $f$, using Lemma~\ref{trace:envelope} and the derivative
rules, we obtain
\[
 \begin{aligned}
 \widehat\alpha(m_f)&=m_{\alpha(f)},\\
 \widehat\alpha(h_f)&=h_{\alpha(f)},\\
 D(\alpha(f))&=\mathcal J(\alpha)\widehat\alpha(D(f)).
 \end{aligned}
\]
Taking $f=\beta(x_i)$, we obtain
$\widehat{\alpha\beta}=\widehat\alpha\widehat\beta$ and the matrix
chain rule. If $\beta$ is invertible, by the chain rule applied to
$\beta\beta^{-1}$ and $\beta^{-1}\beta$ and by
$\widehat\beta\widehat{\beta^{-1}}=\id$, we obtain
$\mathcal J(\beta)^{-1}=\widehat\beta(\mathcal J(\beta^{-1}))$.
\end{proof}

\section{Two trace homomorphisms}
\label{trace:trace-section}

For $m\geq3$, let $\mathcal E_m$ be the subgroup of $\GL_m(\mathcal A)$
generated by elementary matrices and invertible constant diagonal matrices.

\begin{lemma}\label{trace:relative-trace}
If $A\in\mathcal E_m$ and $A\equiv I_m\pmod{\mathcal I}$, then
$\tr(A-I_m)=0$.
\end{lemma}
\begin{proof}
Let $L=K\langle Y_1,\ldots,Y_n,Z_1,\ldots,Z_n\rangle$ be the free
associative algebra, with commutator ideal $C_L$. The homomorphism
$\pi:L\to\mathcal A$ determined by $Y_i\mapsto T_i$, $Z_i\mapsto H_i$
is surjective and induces an isomorphism $L/C_L\simeq S$.
Lifting the elementary and constant diagonal factors of $A$ to $L$,
we obtain $\widetilde A\in\GL_m(L)$ with
$\widetilde A\equiv I_m\pmod{C_L}$.

Consider the free associative algebra over the central coefficient ring
$P=K[t_1,\ldots,t_n]$ on $2n$ variables $U_i,V_i$, $1\leq i\leq n$,
and the homomorphism $\theta$ defined on $L$ by
$\theta(Y_i)=t_i+U_i$, $\theta(Z_i)=V_i$.
Write $a^{(2)}$ for the degree-two component in the variables $U_i,V_i$.
Let $\lambda$ be the $P$-linear map from the degree-two commutator space
to $\mathcal I$ determined by
\[
 [U_i,U_j]\mapsto0,\qquad
 [V_i,U_j]\mapsto B_{ij},\qquad
 [V_i,V_j]\mapsto C_{ij}.
\]
Here $P$ acts on $\mathcal I$ by multiplication by polynomials in the
$T_i$. For every $c\in C_L$, we have $\pi(c)=\lambda(\theta(c)^{(2)})$.
Indeed, it suffices to verify this equality for $c=a[y,z]b$, where
$y,z$ are free generators of $L$. In both expressions, the commutator
is multiplied by the product of the evaluations of $a,b$ at $Y_i=t_i$,
$Z_i=0$. On $\mathcal I$, this follows from centrality, $\mathcal I^2=0$
and $H_i\mathcal I=0$.
Since $\widetilde A\equiv I_m\pmod{C_L}$, the matrix $\theta(\widetilde A)$
is congruent to $I_m$ modulo the commutator ideal of the free associative
algebra over $P$. The proof of \cite[Lemma~4.1]{KofinasUmirbaevAssociative}
works unchanged for any finite number of free noncommuting generators
over a central polynomial coefficient ring; the numbers of free generators
and central variables need not coincide. Applying it here with $2n$ free
generators over $P=K[t_1,\ldots,t_n]$, we obtain
\[
 \tr(A-I_m)=\lambda\bigl((\tr(\theta(\widetilde A)-I_m))^{(2)}\bigr)=0.
\]
\end{proof}

For $X\in\GL_m(\mathcal A)$, $m\geq3$, choose $B\in\mathcal E_m$
with $B\equiv X\pmod{\mathcal I}$. Such a matrix exists by
\cite[Corollary~6.7]{Suslin}: the reduction of $X$ over $S$ is a product
of elementary matrices and a constant invertible diagonal matrix,
whose factors can be lifted to $\mathcal A$. Define
\[
 \mathcal T(X)=\tr(XB^{-1}-I_m)\in\mathcal I.
\]

\begin{proposition}\label{trace:matrix-comparison}
The value of $\mathcal T(X)$ is independent of $B$. For invertible
matrices $X,Y$ of the same size, $\mathcal T(XY)=\mathcal T(X)+\mathcal T(Y)$.
The map $\mathcal T$ vanishes on $\mathcal E_m$, commutes with adjoining
identity blocks, and is natural for $K$-algebra homomorphisms between such
coefficient algebras that preserve their distinguished ideals.
\end{proposition}
\begin{proof}
If $B'$ is another comparison matrix, then
$XB'^{-1}=(XB^{-1})(BB'^{-1})$. Both factors are congruent to the identity
modulo $\mathcal I$. Since $\mathcal I^2=0$, the trace after subtracting the
identity is additive on such products. By Lemma~\ref{trace:relative-trace}
applied to $BB'^{-1}\in\mathcal E_m$, we obtain
$\tr(XB'^{-1}-I_m)=\tr(XB^{-1}-I_m)$.

If $B,C_0$ are comparison matrices for $X,Y$, respectively, then
$BC_0$ is a comparison matrix for $XY$, and
\[
 XY(BC_0)^{-1}=(XB^{-1})B(YC_0^{-1})B^{-1}.
\]
Since $\mathcal I^2=0$, multiplication of elements of $\mathcal I$ by
elements of $\mathcal A$ depends only on their images in $S$. Since
$S$ is commutative and acts on $\mathcal I$, for every matrix $Z$ over
$\mathcal I$ we have
$\tr(BZB^{-1})=\tr(\overline BZ\overline B^{-1})=\tr Z$.
Taking $Z=YC_0^{-1}-I_m$ and using $\mathcal I^2=0$, we obtain
$\mathcal T(XY)=\mathcal T(X)+\mathcal T(Y)$.
For $X\in\mathcal E_m$, take $B=X$. For $\operatorname{diag}(X,I_q)$,
take $\operatorname{diag}(B,I_q)$. If $\theta$ is a $K$-algebra
homomorphism between such coefficient algebras preserving their
distinguished ideals, then $\theta(B)$ is a comparison matrix for
$\theta(X)$, and hence $\mathcal T(\theta(X))=\theta(\mathcal T(X))$.
\end{proof}

For matrices of size less than three, define $\mathcal T$ by adjoining
an identity block to obtain size three. By Proposition~\ref{trace:matrix-comparison},
adjoining any further identity blocks leaves its value unchanged, and the
other properties of the proposition also hold in these sizes.
For $\phi\in\IAut(Q_n)$ define
$\Psi(\phi)=(\mu(\phi),\omega(\phi))\in\Omega^2\oplus\Omega^2$
by identifying $\mathcal T(\mathcal J(\phi))\in\mathcal I$ with the pair
of differential forms of Lemma~\ref{trace:normal-form}, with the
$B$-component first.

\begin{theorem}[Poisson trace theorem]\label{trace:main}
The map $\Psi$ is a homomorphism from $\IAut(Q_n)$ to the additive group
of $\Omega^2\oplus\Omega^2$ and vanishes on tame IA automorphisms.
If $\beta\in\Aut(Q_n)$ has polynomial image $g\in\Aut(P)$, then
\[
 \Psi(\beta\phi\beta^{-1})
 =\bigl(g^*\mu(\phi),g^*\omega(\phi)\bigr)
 \qquad(\phi\in\IAut(Q_n)),
\]
where $g^*$ substitutes $g(t)$ for $t$ and sends $dt_i$ to $dg_i$
on each summand separately.
The trace commutes with adjoining free generators. Therefore,
every IA automorphism with nonzero $\Psi$ is stably wild.
\end{theorem}

\begin{proof}
For $\beta\in\Aut(Q_n)$, write $F(\beta)=\mathcal T(\mathcal J(\beta))$.
For $\alpha,\beta\in\Aut(Q_n)$, by Lemma~\ref{trace:chain-rule} and
Proposition~\ref{trace:matrix-comparison},
\[
 F(\alpha\beta)=F(\alpha)+\widehat\alpha(F(\beta)).
\]
By Lemma~\ref{trace:chain-rule}, the restriction of $\widehat\phi$ to
$\mathcal I$ is the identity for every IA automorphism $\phi$.
Therefore, $F(\phi\psi)=F(\phi)+F(\psi)$ for IA automorphisms
$\phi,\psi$, and hence $\Psi$ is a homomorphism.

If $\beta$ is elementary, changing $x_k$ to $ax_k+f$, with
$a\in K^\times$ and $f$ independent of $x_k$, then $D_k(f)=0$.
Its refined Fox Jacobian matrix is a product of elementary matrices
and a constant invertible diagonal matrix, so it belongs to
$\mathcal E_n$ for $n\geq3$. For $n=2$, the corresponding stabilized
matrix belongs to $\mathcal E_3$. Therefore, $F(\beta)=0$.
By the displayed identity, $F$ vanishes on every tame automorphism.

For $\phi\in\IAut(Q_n)$ and $\beta\in\Aut(Q_n)$, by the same identity,
\begin{align*}
 F(\beta\phi\beta^{-1})
 &=F(\beta)+\widehat\beta(F(\phi))+
       \widehat\beta(F(\beta^{-1}))\\
 &=\widehat\beta(F(\phi)),
\end{align*}
where the last equality follows by applying the identity to
$\beta\beta^{-1}$. By Lemma~\ref{trace:chain-rule}, the action of
$\widehat\beta$ on $\mathcal I$ is the polynomial pullback on each
summand separately.

By the ordered monomial basis in the proof of Lemma~\ref{trace:normal-form},
adjoining free generators induces an embedding of the corresponding
coefficient algebras. On their distinguished ideals, this is the natural
inclusion of pairs of polynomial differential forms. Since stabilization
appends an identity block to the refined Fox Jacobian matrix, by
Proposition~\ref{trace:matrix-comparison} we obtain compatibility of
$\Psi$ with stabilization. Therefore, an IA automorphism with nonzero trace is stably wild.
\end{proof}

By equivariance, every polynomial conjugate of an elementary IA
automorphism belongs to $\ker\Psi$, even when the polynomial conjugator
is wild.

\begin{lemma}\label{trace:one-row}
If $C_i(h)$ is an IA automorphism, then $D_i(h)\in\mathcal I$ and,
under the identification of Lemma~\ref{trace:normal-form}, $D_i(h)$
corresponds to $\Psi(C_i(h))$.
For pairwise distinct $i,j,k$ and $f\in R$, write
$\eta_{jk}=dt_j\wedge dt_k$. Then
\[
 \Psi(T_{i;jk}(f))=
 \left(\frac{\partial f}{\partial t_i}(t,0)\,\eta_{jk},
       -\frac{\partial f}{\partial u_i}(t,0)\,\eta_{jk}\right),
\]
where $(t,0)$ denotes evaluation at $u_1=\cdots=u_n=0$.
\end{lemma}

\begin{proof}
By Lemma~\ref{prelim:chein}, $\partial_i(h)=0$. Therefore, by
Lemma~\ref{trace:derivative-well-defined}, $D_i(h)\in\mathcal I$.
Write $v=D(h)$. Then $B=I_n+(v-v_ie_i)e_i^\T$ is a product of
elementary matrices congruent to $\mathcal J(C_i(h))=I_n+ve_i^\T$
modulo $\mathcal I$. Since
$(I_n+ve_i^\T)B^{-1}=I_n+v_ie_ie_i^\T$,
we obtain $\mathcal T(\mathcal J(C_i(h)))=v_i$ (using the stabilized
comparison matrix if $n=2$).

For $m\in J$, the bracket rule reads
$D_i(u_a m)=D_i(m)H_a-\delta_{ia}h_m$. Take $c=c_{jk}$ with
$i\notin\{j,k\}$. Then $D_i(c)=0$, $m_c=B_{jk}$ and $h_c=C_{jk}$,
so $D_i(u_a c)=-\delta_{ia}C_{jk}$. For $|\beta|\geq1$ we have
$s(u^\beta c)=0$, hence $m_{u^\beta c}=h_{u^\beta c}=0$.
Since $\mathcal I H_a=0$, by induction on $|\beta|$ we obtain
$D_i(u^\beta c)=0$ for $|\beta|\geq2$. In the expansion of $f$ in the adjoint variables,
only its constant term $p=f(t,0)$ and the coefficient
$p_i=(\partial f/\partial u_i)(t,0)$ of $u_i$ contribute. By the product rule,
$D_i(fc)=(\partial p/\partial t_i)(T)B_{jk}-p_i(T)C_{jk}$.
\end{proof}

\begin{lemma}\label{trace:kernel-subgroups}
For any one of the additive maps $\mu,\omega,d\mu,d\omega$, denoted
by $\Delta$, the subgroup $\ker\Delta$ of $\IAut(Q_n)$ is preserved
by polynomial conjugation, and $\ker\Delta\rtimes\Aut(P)$ is a subgroup
of $\Aut(Q_n)$ whose intersection with $\IAut(Q_n)$ is $\ker\Delta$.
\end{lemma}

\begin{proof}
By Theorem~\ref{trace:main} and the identity $dg^*=g^*d$, each of the
four kernels is preserved by polynomial conjugation. By the splitting
of Lemma~\ref{prelim:split}, we obtain the subgroup and intersection
assertions.
\end{proof}

For $I\subseteq\{1,\ldots,n\}$, let $G_I$ be the subgroup of
$\IAut(Q_n)$ fixing $x_i$ for all $i\in I$.

\begin{proposition}\label{trace:surjectivity}
If $n-|I|\geq4$, or if $n-|I|\geq3$ and $\operatorname{char}K\ne2$,
then $\Psi(G_I)=\Omega^2\oplus\Omega^2$.
\end{proposition}
\begin{proof}
Write $\eta_{jk}=dt_j\wedge dt_k$. For pairwise distinct $i,j,k$
with $i\notin I$ and $p\in P$, by Lemma~\ref{trace:one-row}, we obtain
\[
 \Psi(T_{i;jk}(p))=\left(\frac{\partial p}{\partial t_i}\eta_{jk},0\right),
 \qquad
 \Psi(T_{i;jk}(-pu_i))=(0,p\eta_{jk}).
\]
In the proof of \cite[Proposition~4.4]{KofinasUmirbaevAssociative},
all pairs $(p\eta_{jk},0)$ are obtained under the stated hypotheses
from the first formula by addition, subtraction and pullback along
elementary polynomial substitutions fixing the coordinates in $I$.
Each such substitution lifts to an automorphism normalizing $G_I$,
and by Theorem~\ref{trace:main} its action on the trace pair is the
same pullback. Hence $\Omega^2\oplus\{0\}\subseteq\Psi(G_I)$.
For each $j<k$, choose $i\notin I\cup\{j,k\}$. By the second formula,
$(0,p\eta_{jk})\in\Psi(G_I)$ for every $p\in P$.
\end{proof}

For every $n\geq3$, by the second formula we obtain
$\{0\}\oplus\Omega^2\subseteq\operatorname{im}\Psi$ over every field.
In particular, $\omega$ is surjective.

\section{Tameness and stable tameness}

We use the coefficient transfer method of
\cite[Sections~5 and 7]{KofinasUmirbaevAssociative}.

We identify the algebras and coefficient rings in smaller ranks with
their natural images in larger ranks. When the rank must be specified,
write $J(Q_n)$ for the bracket ideal of $Q_n$. Set
$\mathfrak u=(u_1,\ldots,u_n)R$. For $j<k$, let $U_{jk}$ be the subgroup
consisting of the automorphisms $\phi_V:x_i\mapsto x_i+V_ic_{jk}$,
where $V\in R^n$ and $V_j=V_k=0$. These automorphisms fix $Rc_{jk}$
pointwise by Lemma~\ref{prelim:linearity}, so
$\phi_V\phi_W=\phi_{V+W}$ and $\phi_V^{-1}=\phi_{-V}$.
Let $L_{jk}=\{V\in R^n:V_j=V_k=0,\ \phi_V\in\TAut(Q_n)\}$.
This is an additive subgroup. All congruences between columns below
are modulo $L_{jk}$. In an enlarged rank, $U_{jk}$ and $L_{jk}$ refer
to the corresponding groups in that rank.

\begin{lemma}\label{tame:difference}
Suppose that $n\geq5$, or that $n=4$ and $\operatorname{char}K\ne3$.
For $j<k$, $i\notin\{j,k\}$ and $h\in R$,
\begin{enumerate}
\item[(i)] $u_ahe_i\in L_{jk}$ for $a\ne i$;
\item[(ii)] $h(u_ie_i-u_se_s)\in L_{jk}$ for $s\notin\{i,j,k\}$;
\item[(iii)] $\mathfrak u^2e_i\subseteq L_{jk}$.
\end{enumerate}
\end{lemma}
\begin{proof}
For (i), first suppose that $n\geq5$ or $a\in\{j,k\}$. By additivity,
it suffices to take $h=h_1h_2$ with $h_1\in K[t_i,u_i]$ and $h_2$
independent of $t_i,u_i$. Choose $\ell\notin\{i,j,k,a\}$. The maps
$T_{\ell;jk}(h_1)$ and $T_{i;\ell a}(h_2)$ are elementary. Both fix
$h_1c_{jk}$, and the former changes $c_{\ell a}$ by
$u_a h_1c_{jk}$. By Lemma~\ref{prelim:linearity}, their commutator is
$T_{i;jk}(u_ah)$. For $n=4$ and $a\notin\{i,j,k\}$, the two linear
conjugations in the proof of Lemma~\ref{gen:external-induction} apply
with the entire coefficient $h$ in place of $q$. By the first case,
the four terms removed in those calculations are tame. Adding the two
remaining increments, we obtain $3u_ahe_i\in L_{jk}$. Applying the
calculation to $h/3$, we obtain $u_ahe_i\in L_{jk}$.

Let $g:x_s\mapsto x_s+b$, fixing the remaining generators, where
$b\in P$ is independent of $t_s$ and $s\notin\{i,j,k\}$. For $a\in R$,
by Lemma~\ref{prelim:split} and the fact that $g$ fixes $c_{jk}$,
\[
 gT_{i;jk}(a)g^{-1}=\phi_{a^g(e_i-(\partial b/\partial t_i)e_s)}.
\]
For (ii), take $b=t_i$ and $a=u_sh^{g^{-1}}$. By (i), $ae_i\in L_{jk}$.
Thus $(u_s+u_i)h(e_i-e_s)\in L_{jk}$. Subtracting $u_she_i$ and
adding $u_ihe_s$, which belong to $L_{jk}$ by (i), we obtain
$h(u_ie_i-u_se_s)\in L_{jk}$.
For (iii), by (ii) and (i),
$u_ih(u_ie_i-u_se_s)+u_iu_she_s=u_i^2he_i\in L_{jk}$.
Every other product $u_au_bhe_i$, with $(a,b)\ne(i,i)$, belongs to
$L_{jk}$ by (i).
\end{proof}

\begin{proposition}\label{tame:transfer}
Under the hypotheses of Lemma~\ref{tame:difference}, let $i,s,j,k$ be
pairwise distinct, with $j<k$, and let $f\in R$ be independent of
$t_s,u_s$. Then
\[
 fe_i\equiv
 \left(t_s\frac{\partial f}{\partial t_i}(t,0)+
 u_s\frac{\partial f}{\partial u_i}(t,0)\right)e_s\pmod{L_{jk}}.
\]
\end{proposition}
\begin{proof}
First let $b\in P$ be independent of $t_s$. For the elementary
automorphism $g:x_s\mapsto x_s+b$, conjugate the elementary map
$T_{i;jk}(t_s)$ by $g$. By the conjugation formula in the proof of
Lemma~\ref{tame:difference}, $(t_s+b)(e_i-(\partial b/\partial t_i)e_s)$
belongs to $L_{jk}$. Both $t_se_i$ and $b(\partial b/\partial t_i)e_s$
correspond to elementary automorphisms. Cancelling these columns, we
obtain $be_i\equiv t_s(\partial b/\partial t_i)e_s$.
For general $f$, expand in the adjoint variables modulo $\mathfrak u^2$.
By Lemma~\ref{tame:difference}(i),(iii),
$fe_i\equiv(f(t,0)+u_i(\partial f/\partial u_i)(t,0))e_i$.
Applying the preceding polynomial transfer and
Lemma~\ref{tame:difference}(ii) to the two terms, respectively, we
obtain the assertion.
\end{proof}

\begin{proposition}\label{tame:extension}
Let $n\geq4$ and $z=x_{n+1}$ be an additional free generator. Every
$\phi\in\IAut(Q_n)$ has a tame extension $\tau$ to $Q_{n+1}$ satisfying
$\tau(z)=z+za+[b,z]$, where $a,b\in J(Q_n)$.
\end{proposition}
\begin{proof}
Suppose that $\tau_1,\tau_2$ restrict to automorphisms $\phi_1,\phi_2$
of $Q_n$ and that $\tau_i(z)=z+za_i+[b_i,z]$, with $a_i,b_i\in J(Q_n)$
for $i=1,2$. Since $J(Q_{n+1})^2=[J(Q_{n+1}),J(Q_{n+1})]=0$,
\[
 (\tau_1\tau_2)(z)=z+z(a_1+\phi_1(a_2))+[b_1+\phi_1(b_2),z].
\]
Thus these extensions are closed under composition. Each polynomial
conjugator in $\mathcal Q$ and its inverse extend by fixing $z$ to
tame automorphisms with $a=b=0$. By Theorem~\ref{main:IA} and
Lemma~\ref{prelim:chein}, it suffices to extend each $T_{i;jk}(f)$,
$j<k$. Write $p=(\partial f/\partial t_i)(t,0)$ and
$r=(\partial f/\partial u_i)(t,0)$. By Proposition~\ref{tame:transfer}
in rank $n+1$, the column $fe_i-(t_{n+1}p+u_{n+1}r)e_{n+1}$ belongs
to $L_{jk}$. The corresponding tame automorphism restricts to
$T_{i;jk}(f)$ and sends $z$ to $z-zpc_{jk}-[rc_{jk},z]$.
\end{proof}

\begin{proof}[Proof of the stable-tameness assertion of Theorem~\ref{main:tameness}]
Necessity follows from Theorem~\ref{trace:main}. Suppose that
$\Psi(\phi)=0$ and first let $n\geq4$. Write $\phi^+$ for the extension
fixing $z=x_{n+1}$. By Proposition~\ref{tame:extension}, choose a tame
extension $\tau$ with $\tau(z)=z+za+[b,z]$, where $a,b\in J(Q_n)$.
Then $\eta=\tau(\phi^+)^{-1}$ fixes $Q_n$ pointwise, maps $z$ to
$z+za+[b,z]$, and satisfies $\Psi(\eta)=0$. Since $a,b\in J(Q_n)$,
we have $D_{n+1}(a)=D_{n+1}(b)=0$. By the derivative rules,
\[
 D_{n+1}(za+[b,z])=m_a-h_b=B(s(a))-C(s(b)).
\]
By Lemma~\ref{trace:one-row}, $\Psi(\eta)=(s(a),-s(b))$. Since
$\Psi(\eta)=0$ and $\ker s=\mathfrak uJ(Q_n)$, we may write
$a=\sum_{j<k}a_{jk}c_{jk}$ and $b=\sum_{j<k}b_{jk}c_{jk}$, with
$a_{jk},b_{jk}\in\mathfrak u$ in the original rank. Hence every coefficient
$t_{n+1}a_{jk}+u_{n+1}b_{jk}$ belongs to $(u_1,\ldots,u_n)$ times
the coefficient ring in rank $n+1$. By Lemma~\ref{tame:difference}(i),
each corresponding map $T_{n+1;jk}(t_{n+1}a_{jk}+u_{n+1}b_{jk})$ is
tame. Their product is $\eta$, so $\phi^+=\eta^{-1}\tau$ is tame.
For $n=3$, extend first to $Q_4$ fixing $x_4$ and apply the preceding
case, using compatibility of $\Psi$ with stabilization.
\end{proof}

\begin{proposition}\label{tame:fixed-pair}
Let $\operatorname{char}K=0$ and $n\geq4$. For $j<k$, every
$\phi_V\in U_{jk}$ and every $s\notin\{j,k\}$, there exists $q\in R$
such that $\phi_V T_{s;jk}(q)^{-1}\in U_{jk}\cap\TAut(Q_n)$.
Moreover, $U_{jk}\cap\ker\Psi\subseteq\TAut(Q_n)$.
\end{proposition}
\begin{proof}
For $i\notin\{j,k\}$, write $V_i=f_i+\sum_a u_a h_{ia}+k_i$, where
$f_i,h_{ia}\in P$ and $k_i\in\mathfrak u^2$. By
Lemma~\ref{tame:difference}, $V\equiv\sum_{i\notin\{j,k\}}f_ie_i+u_she_s$,
where $h=\sum_{i\notin\{j,k\}}h_{ii}$. For $i\notin\{j,k,s\}$,
$m\geq0$ and $a\in K[t_v:v\notin\{i,s\}]$, the map
$T_{i;jk}(at_s^m)$ is elementary. Conjugating it by
$x_s\mapsto x_s+\lambda x_i$, $\lambda\in K$, we obtain
$a(t_s+\lambda t_i)^m(e_i-\lambda e_s)\in L_{jk}$.
For each $m$, choose $m+1$ distinct $\lambda\in K$. In characteristic
zero, the binomial formula and the Vandermonde determinant express the
degree-$m$ component of $f_i$ in $t_i,t_s$ in the form
$\sum_\lambda a_\lambda(t_s+\lambda t_i)^m$, with
$a_\lambda\in K[t_v:v\notin\{i,s\}]$. Taking $a=a_\lambda$ in the
corresponding columns and adding over $\lambda$, then adding the
resulting columns for all homogeneous components, we obtain
$f_ie_i\equiv a_ie_s$ for some $a_i\in P$. Therefore,
$V\equiv(g+u_sh)e_s$ for some $g\in P$. Take $q=g+u_sh$.

If $\Psi(\phi_V)=0$, by Lemma~\ref{trace:one-row} and the vanishing
of the traces on tame IA automorphisms, $h=0$ and
$\partial g/\partial t_s=0$. Since $\operatorname{char}K=0$, $g$ is
independent of $t_s$. Thus $T_{s;jk}(g)$ is elementary, and
$\phi_V\in\TAut(Q_n)$.
\end{proof}

Let $\Gamma$ be the subgroup generated by all IA Chein automorphisms.
By Lemma~\ref{prelim:chein}, it is generated by the subgroups $U_{jk}$.

\begin{proposition}\label{tame:gamma}
If $\operatorname{char}K=0$ and $n\geq5$, then
$\Gamma\cap\ker\Psi=\langle U_{jk}\cap\ker\Psi:j<k\rangle
\subseteq\TAut(Q_n)$.
\end{proposition}
\begin{proof}
Let $N=\langle U_{jk}\cap\ker\Psi:j<k\rangle$. By
Proposition~\ref{tame:fixed-pair}, $N\subseteq\TAut(Q_n)\cap\ker\Psi$.
Let $\alpha=T_{i;ab}(f)$, where $a<b$, and fix $j<k$. Choose
$s\notin\{a,b,j,k\}$. By Proposition~\ref{tame:fixed-pair}, there is
$\alpha'=T_{s;ab}(q)$ such that $\alpha(\alpha')^{-1}\in N$.
Since $\alpha'$ fixes $x_j,x_k$ and acts $R$-linearly on $J$, it fixes
$Rc_{jk}$ pointwise. For $m\in Rc_{jk}$ and $p\in P$, we have
$pm\in Rc_{jk}$ and
$[m,p]=\sum_i(\partial p/\partial t_i)u_im\in Rc_{jk}$.
Since $J^2=[J,J]=0$, $Rc_{jk}$ is a Poisson ideal. For $\beta\in U_{jk}$,
$\alpha'\beta(\alpha')^{-1}$ fixes $x_j,x_k$ and induces the identity
modulo $Rc_{jk}$. Therefore, it belongs to $U_{jk}$, and
$[\alpha',\beta]\in U_{jk}\cap\ker\Psi\subseteq N$.
If $\beta\in U_{jk}\cap\ker\Psi$, then
$\alpha'\beta(\alpha')^{-1}\in N$, and hence also
$\alpha\beta\alpha^{-1}\in N$. Applying this to all generators and
their inverses, we obtain $N\trianglelefteq\Gamma$.

Modulo $N$, the images of $\alpha$ and $\alpha'$ coincide and the
images of $\alpha'$ and $\beta$ commute. Hence $\Gamma/N$ is abelian.
Every $\phi\in\Gamma\cap\ker\Psi$ is then congruent modulo $N$ to a
product of maps $\phi_{jk}\in U_{jk}$, one for each $j<k$, with
$\sum_{j<k}\Psi(\phi_{jk})=0$. By Lemma~\ref{trace:one-row}, both
components of $\Psi(\phi_{jk})$ belong to $P\,dt_j\wedge dt_k$.
The $P$-linear independence of the $dt_j\wedge dt_k$ implies
$\Psi(\phi_{jk})=0$ for every pair. Thus $\Gamma\cap\ker\Psi=N$.
\end{proof}

\begin{proof}[Proof of the ordinary-tameness assertion of Theorem~\ref{main:tameness}]
Let $\operatorname{char}K=0$, $n\geq5$, and write $T=\TAut(Q_n)$.
The group $\mathcal Q$ is generated by linear transvections, nonzero
coordinate scalings and the maps $x_i\mapsto x_i+\lambda x_jx_k$
for pairwise distinct $i,j,k$ and $\lambda\in K$. Let $g$ be such a
generator or its inverse. After a permutation, $g$ fixes $x_2,\ldots,x_n$
and $g^{-1}(x_1)$ belongs to the subalgebra generated by $x_1,x_2,x_3$.

In a factorization of $\gamma\in\Gamma$, replace each $T_{i;jk}(f)$,
$j<k$, by $\delta=T_{s;jk}(q)$ with $s\notin\{2,3,j,k\}$ and the
same trace pair, using Proposition~\ref{tame:fixed-pair} and
Theorem~\ref{trace:main}. For $v\notin\{1,s\}$,
$\delta$ fixes $g^{-1}(x_v)=x_v$. If $s\ne1$, it also fixes
$g^{-1}(x_1)$. Thus $g\delta g^{-1}$ is an IA Chein automorphism.
The product $\gamma'$ of the replacements satisfies
$\Psi(\gamma')=\Psi(\gamma)$ and $g\gamma'g^{-1}\in\Gamma$.
By Proposition~\ref{tame:gamma}, $(\gamma')^{-1}\gamma\in T$, so
$g\gamma=(g\gamma'g^{-1})\,g\,((\gamma')^{-1}\gamma)\in\Gamma T$.
Thus $\Gamma T$ is preserved by left multiplication by the generators
of $\mathcal Q$ and their inverses, and also by $\Gamma$.
By Theorem~\ref{main:IA}, $\IAut(Q_n)\subseteq\Gamma T$.

If $\phi\in\IAut(Q_n)$ and $\Psi(\phi)=0$, write $\phi=\gamma\theta$
with $\gamma\in\Gamma$ and $\theta\in T\cap\IAut(Q_n)$. By
Theorem~\ref{trace:main}, $\Psi(\gamma)=0$. By
Proposition~\ref{tame:gamma}, $\gamma\in T$, so $\phi\in T$.
The converse follows from Theorem~\ref{trace:main}.
\end{proof}

\begin{corollary}\label{tame:coordinates}
Let $n\geq4$ and let $\phi\in\Aut(Q_n)$ induce a tame automorphism of
$P$. Suppose that $I\subseteq\{1,\ldots,n\}$ satisfies $|I|\leq n-4$,
or that $\operatorname{char}K\ne2$ and $|I|\leq n-3$. Then a tame
automorphism of $Q_{n+1}$ agrees with $\phi$ on all $x_i$ for $i\in I$
and fixes $x_{n+1}$. If $\operatorname{char}K=0$ and $n\geq5$, there
is such a tame automorphism in rank $n$ for every $I$ with $|I|\leq n-3$.
\end{corollary}
\begin{proof}
Choose the tame polynomial lift $\theta$ of the polynomial image of
$\phi$ and write $\gamma=\theta^{-1}\phi$. By
Proposition~\ref{trace:surjectivity}, choose $\psi\in G_I$ with
$\Psi(\psi)=\Psi(\gamma)$. Then $\phi\psi^{-1}=\theta\gamma\psi^{-1}$
agrees with $\phi$ on all $x_i$ with $i\in I$. Since
$\gamma\psi^{-1}\in\ker\Psi$, by Theorem~\ref{main:tameness} its
extension fixing $x_{n+1}$ is tame. Under the characteristic-zero and
rank hypotheses of the last assertion, $\gamma\psi^{-1}$ is itself
tame.
\end{proof}

\begin{proposition}\label{tame:inner}
Let $n\geq3$ and $w\in J$. The map $\iota_w:x_i\mapsto x_i+[w,x_i]$
for $1\leq i\leq n$ is an IA automorphism with
$\Psi(\iota_w)=(0,-(n-1)s(w))$. It is stably tame if and only if
$(n-1)w\in\mathfrak uJ$. In characteristic zero and rank at least
five, the same condition is equivalent to tameness.
\end{proposition}
\begin{proof}
The Jacobian matrix $I_n+\partial(w)u$ belongs to $G$ by
$u\partial(w)=0$ and $\det(I_n+\partial(w)u)=1+u\partial(w)=1$.
By Proposition~\ref{prelim:matrix}, $\iota_w$ is an IA automorphism.
Write $v=D(w)$. By Lemma~\ref{trace:derivative-well-defined},
$Hv=h_w=C(s(w))\in\mathcal I$. By the bracket rule,
$\mathcal J(\iota_w)=I_n+vH-h_wI_n=(I_n+vH)(I_n-h_wI_n)$.
Since $Hh_w=h_wH=0$, we have $(vH)^2=vh_wH=0$. Also, $h_w^2=0$,
so both factors are invertible.
By elementary block row and column operations on
$\begin{pmatrix}I_n&v\\-H&1\end{pmatrix}$, we obtain both
$\operatorname{diag}(I_n+vH,1)$ and
$\operatorname{diag}(I_n,1+Hv)$. Therefore, by
Proposition~\ref{trace:matrix-comparison},
$\mathcal T(I_n+vH)=\mathcal T(\operatorname{diag}(I_n,1+h_w))=h_w$.
Also, $\mathcal T(I_n-h_wI_n)=-nh_w$. Hence
$\mathcal T(\mathcal J(\iota_w))=-(n-1)h_w$ and the trace formula follows.
Since $\ker s=\mathfrak uJ$, by Theorem~\ref{main:tameness} we obtain
the tameness assertions.
\end{proof}

\section{Applications of the trace homomorphisms}
\label{trace:independence-section}\label{trace:wild-section}

\begin{theorem}\label{trace:independence}
Let $n\geq4$ and $\operatorname{char}K\ne2$. For every $s\in\mathcal S$,
\[
 s\notin\langle\GL_n(K),\,r\in\mathcal S\setminus\{s\}:
 \deg r\leq\deg s\rangle.
\]
\end{theorem}

\begin{proof}
Write $\eta=dt_2\wedge dt_3$. By Lemma~\ref{trace:one-row}, we obtain
\[
\begin{array}{c|cc}
 &\mu&\omega\\ \hline
 \sigma&0&0\\
 \rho&\eta&0\\
 \tau&0&-\eta\\
 \alpha&2t_1\eta&0\\
 \chi&0&-t_1\eta
\end{array}
\]
Since the polynomial image of $\langle\GL_n(K),\sigma\rangle$ is linear,
this subgroup does not contain $\epsilon$. Since every element of
$\langle\GL_n(K),\epsilon\rangle$ preserves the associative polynomial
subalgebra of $Q_n$, this subgroup does not contain $\sigma$.

By Lemma~\ref{trace:kernel-subgroups}, we have
\[
\begin{aligned}
 \langle\GL_n(K),\epsilon,\sigma,\tau\rangle
 &\subseteq\ker\mu\rtimes\Aut(P),\\
 \langle\GL_n(K),\epsilon,\sigma,\rho\rangle
 &\subseteq\ker\omega\rtimes\Aut(P).
\end{aligned}
\]
Since $\mu(\rho)=\eta\ne0$ and $\omega(\tau)=-\eta\ne0$, neither
$\rho$ nor $\tau$ belongs to its corresponding subgroup.
Similarly, by Lemma~\ref{trace:kernel-subgroups}, we have
\[
\begin{aligned}
 \langle\GL_n(K),\epsilon,\sigma,\rho,\tau,\chi\rangle
 &\subseteq\ker(d\mu)\rtimes\Aut(P),\\
 \langle\GL_n(K),\epsilon,\sigma,\rho,\tau,\alpha\rangle
 &\subseteq\ker(d\omega)\rtimes\Aut(P).
\end{aligned}
\]
Since $d\mu(\alpha)=2\,dt_1\wedge dt_2\wedge dt_3\ne0$ and
$d\omega(\chi)=-dt_1\wedge dt_2\wedge dt_3\ne0$, we obtain the
remaining exclusions.
\end{proof}

\begin{remark}\label{trace:char-two}
Suppose that $n\geq4$ and $\operatorname{char}K=2$. Write $c=[x_2,x_3]$ and let
$s=C_1(x_4)$ and $e=C_4(x_1^2)$. By direct substitution, we obtain
$[s,\rho]=C_1(x_4c)$. By the factorization of $A_2$ in the proof of
Theorem~\ref{trace:wild-families}, we have $[e,[s,\rho]]=\alpha$.
Therefore, $\alpha\in\langle\GL_n(K),\epsilon,\rho\rangle$.
The exclusions for $\epsilon,\sigma,\rho,\tau,\chi$ remain valid in
characteristic two.
\end{remark}

\begin{remark}\label{trace:independence-scope}
The four trace exclusions remain valid when the polynomial generators in
the corresponding subgroups are replaced by $\Aut(P)$.
In Theorem~\ref{trace:independence}, we establish degree-wise independence
of the specified six automorphisms, not minimality among all homogeneous
generating sets.
\end{remark}

\begin{theorem}\label{trace:wild-families}
Let $K$ be an arbitrary field and $n\geq3$. For $m\geq1$ and $r\geq0$,
the maps $A_m$ and $B_r$ defined in Section~1 are IA Chein automorphisms with homogeneous increments of
degrees $m+2$ and $r+3$, and
\[
 \Psi(A_m)=(m t_1^{m-1}\eta,0),\qquad
 \Psi(B_r)=(0,-t_1^r\eta),
 \qquad\eta=dt_2\wedge dt_3.
\]
Every $B_r$ is stably wild. The map $A_m$ is stably wild if and only if
$m\cdot1_{K}\ne0$. If $m\cdot1_{K}=0$, then $A_m$ is tame
for $n\geq4$ and is stably tame for $n=3$.
Each of the displayed families consists of pairwise distinct
automorphisms of unbounded degree.
\end{theorem}

\begin{proof}
By Lemma~\ref{prelim:chein}, both families consist of IA Chein
automorphisms. By the description of $J$ in Section~2, their increments
are nonzero and homogeneous of the stated degrees, so the automorphisms
in each family are pairwise distinct.
By Lemma~\ref{trace:one-row}, we obtain the stated trace values.
By Theorem~\ref{trace:main}, every $B_r$ is stably wild, and $A_m$ is
stably wild whenever $m\cdot1_K\ne0$.

Suppose that $m\cdot1_K=0$ and $n\geq4$. Write $c=[x_2,x_3]$ and
consider the elementary automorphisms $g=C_4(x_1^m)$ and
$E=C_1(x_4c)$. Since $c^2=0$ and $m\cdot1_K=0$, we have
$E(x_1^m)=x_1^m$. By direct substitution,
$gEg^{-1}=C_1((x_4+x_1^m)c)$.
Therefore, $A_m=[g,E]$ is tame. For $n=3$, the same factorization
applies after adjoining $x_4$.
\end{proof}

\begin{corollary}\label{trace:four-insufficient}
Let $K$ be an arbitrary field and $n\geq4$, and set
$H_3=\langle\GL_n(K),\epsilon,\sigma,\rho,\tau\rangle$.
Then $A_m\notin H_3$ whenever $m\geq2$ and
$m(m-1)\cdot1_{K}\ne0$, and $B_r\notin H_3$ whenever $r\geq1$
and $r\cdot1_{K}\ne0$. In particular, $\chi=B_1\notin H_3$ and
$H_3\ne\ATAut_0(Q_n)$.
\end{corollary}

\begin{proof}
By the trace values in the proof of Theorem~\ref{trace:independence}
and Lemma~\ref{trace:kernel-subgroups}, both traces of every IA element
of $H_3$ are closed. On the other hand, writing $\eta=dt_2\wedge dt_3$,
\[
\begin{aligned}
 d\mu(A_m)&=m(m-1)t_1^{m-2}\,dt_1\wedge\eta &&(m\geq2),\\
 d\omega(B_r)&=-rt_1^{r-1}\,dt_1\wedge\eta &&(r\geq1).
\end{aligned}
\]
These forms are nonzero under the respective scalar hypotheses.
Taking $r=1$, we obtain the final assertion.
\end{proof}

The first terms are
$A_1=\rho$, $A_2=\alpha$, $B_0=\tau$, and $B_1=\chi$.

\begin{proposition}\label{trace:conjugate-family}
Let $K$ be an arbitrary field and $n\geq3$, and write $c=[x_2,x_3]$.
For every $m\geq1$, the automorphism
\[
 \Gamma_m=
 (x_1+[c,x_1]+(m+1)x_2^m[c,x_2],x_2,\ldots,x_n)
\]
is stably wild and is conjugate to $\tau$ by an elementary polynomial
automorphism. For the indices satisfying $(m+1)\cdot1_{K}\ne0$, the
increments have degree $m+3$ and the automorphisms are pairwise
distinct. If $(m+1)\cdot1_{K}=0$, then $\Gamma_m=\tau$.
In particular, the tame conjugacy class of $\tau$ contains automorphisms
of arbitrarily high degree.
\end{proposition}

\begin{proof}
Let $g_m=C_1(x_2^{m+1})$. Both $g_m$ and $\tau$ fix $c,x_2$.
By direct substitution, we obtain
\[
 (g_m\tau g_m^{-1})(x_1)
 =x_1+[c,x_1+x_2^{m+1}]
 =x_1+[c,x_1]+(m+1)x_2^m[c,x_2],
\]
and all other generators are fixed. Thus $\Gamma_m=g_m\tau g_m^{-1}$.
Since $\tau=B_0$ is stably wild by Theorem~\ref{trace:wild-families}
and $g_m$ is elementary, $\Gamma_m$ is stably wild.
When $(m+1)\cdot1_{K}\ne0$, the final term is nonzero and has degree
$m+3>3$. Therefore, the increments have distinct degrees for these
indices, of which there are infinitely many in every characteristic.
When the scalar vanishes, the displayed formula reduces to $\Gamma_m=\tau$.
\end{proof}

\section*{Use of AI}
OpenAI's ChatGPT 6 was used for checking calculations and arguments, for literature
searches, and for editing. The authors have verified all statements and
proofs and are responsible for them, for the citations, and for the final
presentation.

\end{document}